\documentclass[a4paper]{amsart}

\usepackage{amsmath,amssymb}
\usepackage{amsthm}
\usepackage{mathtools}
\mathtoolsset{showonlyrefs=true}
\usepackage{stmaryrd}

\usepackage{graphicx}
\usepackage{xcolor}

\usepackage{ascmac}

\usepackage{newtxtext}
\usepackage{bbold}
\let\wwhat\widehat

\usepackage[noadjust]{cite}
\usepackage[bookmarks,colorlinks=true,anchorcolor=blue,linkcolor=blue,urlcolor=blue]{hyperref}

\newtheorem{theorem}{Theorem}[section]

\newtheorem{lemma}[theorem]{Lemma}
\newtheorem{corollary}[theorem]{Corollary}
\newtheorem{proposition}[theorem]{Proposition}

\theoremstyle{remark}
\newtheorem{remark}[theorem]{Remark}

\theoremstyle{definition}

\numberwithin{equation}{section}

\newcommand{\bigastsize}[2]{\vcenter{\hbox{\scalebox{#1}{$#2\ast$}}}}
\newcommand{\bigast}{%
    \mathop{\mathchoice
        {\bigastsize{3.0}{\displaystyle}}
        {\bigastsize{1.9}{\textstyle}}
        {\bigastsize{1.9}{\scriptstyle}}
        {\bigastsize{1.9}{\scriptscriptstyle}}%
    }\displaylimits
}

\DeclareMathOperator{\wt}{wt}

\DeclareFontFamily{U}{wncy}{}
\DeclareFontShape{U}{wncy}{m}{n}{<->wncyr10}{}
\DeclareSymbolFont{mcy}{U}{wncy}{m}{n}
\DeclareMathSymbol{\Sh}{\mathbin}{mcy}{`X}
\DeclareMathSymbol{\sh}{\mathbin}{mcy}{`x}

\renewcommand{\boldsymbol}[1]{\text{\bf \textit{#1}}}

\newcommand{\Z}{\mathbb{Z}}
\newcommand{\Q}{\mathbb{Q}}

\newcommand{\R}{\mathbb{R}}

\newcommand{\ZZ}{\mathcal{Z}}
\renewcommand{\AA}{\mathcal{A}}
\renewcommand{\SS}{\mathcal{S}}

\newcommand{\HA}{\wwhat{\AA}}
\newcommand{\HS}{\wwhat{\SS}}

\newcommand{\bk}{\boldsymbol{k}}
\newcommand{\bl}{\boldsymbol{l}}
\newcommand{\pp}{\mathbb{p}}

\def\us#1_#2{\underset{#2}{#1}}
\def\os#1^#2{\overset{#2}{#1}}


\title[$\pp$-adic finite multiple zeta values with alternating $1$ and $3$]{Explicit evaluations of $\pp$-adic finite multiple zeta values\\ with alternating $1$ and $3$}

\author{Kento Fujita}
\address[Kento Fujita]{%
    ARISE analytics, inc.,
    2-21-1 Takanawa, Minato-ku, Tokyo 108-8618, Japan}
\email{19lc001a@al.rikkyo.ac.jp}

\calclayout

\begin{document}
\begin{abstract}
The refined Kaneko--Zagier conjecture suggests a correspondence between
the classes $\zeta(k)\bmod \pi^2\ZZ$ and certain expressions in
Bernoulli numbers.
Hirose, Murahara, and Saito expressed certain coefficients of $t$-adic symmetric multiple zeta values at indices
with alternating $1$ and $3$ as polynomials in Riemann zeta values.
The author subsequently proved their conjectural formula for the
coefficient of $t^2$ at $(\{1,3\}^N)$ modulo $\pi^2\ZZ$.
In this paper, we give direct proofs of finite analogues of these formulas in terms of
Bernoulli numbers.
We also generalize the diagonal sums in the proofs and express them as
polynomials in Riemann zeta values and Bernoulli numbers on the symmetric
and finite sides, respectively.
\end{abstract}
\maketitle

\tableofcontents

\section{Introduction}\label{sec:introduction}

\subsection{Background}

An index is a finite sequence of positive integers, including the
empty sequence $\emptyset$.  Its weight is
$\wt(\bk):=k_1+\cdots+k_r$ for $\bk=(k_1,\ldots,k_r)$, with
$\wt(\emptyset):=0$.  An index is admissible if it is empty or its
last component is greater than $1$.  For an admissible index $\bk=(k_1,\ldots,k_r)$, the
multiple zeta value (MZV) is
\begin{equation}
    \zeta(\bk)
    :=
    \sum_{0<n_1<\cdots<n_r}
    \frac{1}{n_1^{k_1}\cdots n_r^{k_r}}\in\R,
    \label{eq:zeta(bk)=sum_(0<n_1<cdots<n_r)frac(1)(n_1^(k_1)cdotsn_r^(k_r))-in-R}
\end{equation}
while $\zeta(\emptyset)$ is set to be $1$.
The $\Q$-algebra generated by all MZVs is denoted by $\ZZ$.
For an index $\bk$, the notation
$\zeta^*(\bk)$ stands for the constant term of its harmonic
regularization.  Thus $\zeta^*(1)=0$, and
$\zeta^*(\bk)=\zeta(\bk)$ for admissible $\bk$; see \cite{IKZ06}.

Finite multiple zeta values (FMZVs) and symmetric multiple zeta
values (SMZVs) are two variants of MZVs.
Kaneko and Zagier \cite{KZ} conjectured a correspondence between
these two objects, and many parallel relations supporting this
conjecture have since been established, such as sum formulas
and analogues of the Aoki--Ohno relation
(see, for example,
\cite{SW15,Murahara16,KOS19,FK21}).
The present paper concerns their $\pp$-adic and $t$-adic refinements.

Following \cite{Rosen15,Seki19}, for $n\geq1$, the ring
\begin{equation}
    \AA_n
    :=
    \biggl(
        \prod_p
        \Z/p^n\Z
    \biggr)
    \bigg/
    \biggl(
        \bigoplus_p\Z/p^n\Z
    \biggr)
    \label{eq:AA_n=(prod_pZ/p^nZ)bigg/(bigoplus_pZ/p^nZ)}
\end{equation}
is equipped with the discrete topology, where $p$ runs over all
primes, and $\HA:=\varprojlim_n\AA_n$.
Let $\pi_n:\HA\to\AA_n$ be the natural projection and
$\pp:=((p\bmod p^n)_p)_n\in\HA$, with $\pp_n:=\pi_n(\pp)$.
For an index $\bk=(k_1,\ldots,k_r)$ and a positive integer $N$, set
\begin{equation}
    \zeta_{<N}(\bk)
    :=
    \sum_{0<n_1<\cdots<n_r<N}
    \frac{1}{n_1^{k_1}\cdots n_r^{k_r}}\in\Q,
    \label{eq:zeta_(<N)(bk)=sum_(0<n_1<cdots<n_r<N)frac(1)(n_1^(k_1)cdotsn_r^(k_r))-in-Q}
\end{equation}
while $\zeta_{<N}(\emptyset)$ is set to be $1$.
The $\pp$-adic FMZV and its projection to $\AA_n$ are
\begin{align}
    \zeta_{\HA}(\bk)
    &:=
    \bigl(
        (
        \zeta_{<p}(\bk)\bmod p^n)_p
    \bigr)_n\in\HA,
    \label{eq:zeta_(HA)(bk)=((zeta_(<p)(bk)bmodp^n)_p)_n-in-HA}
\\
    \zeta_{\AA_n}(\bk)
    &:=\pi_n(
    \zeta_{\HA}(\bk))\in\AA_n.
    \label{eq:zeta_(AA_n)(bk)=pi_n(zeta_(HA)(bk))-in-AA_n}
\end{align}
Note that the ordinary FMZVs are the values $\zeta_{\AA_1}(\bk)$.

As symmetric counterparts of $\pp$-adic FMZVs, $t$-adic SMZVs
generalize the ordinary SMZVs.  Their construction and variants
were developed by Jarossay and
Ono--Seki--Yamamoto \cite{Jar24,OSY}.
For an index $\bk=(k_1,\ldots,k_r)$ and a nonnegative integer $m$, let
\begin{equation}
    \zeta_m^*(\bk)
    :=
    \sum_{\substack{l_1,\ldots,l_r\geq0\\
            l_1+\cdots+l_r=m}}
    \biggl(
        \prod_{j=1}^r
        \binom{k_j+l_j-1}{l_j}
    \biggr)
    \zeta^*(k_1+l_1,\ldots,k_r+l_r)\in\ZZ,
    \label{eq:zeta_m^*(bk)}
\end{equation}
while $\zeta_m^*(\emptyset)$ is set to be $\delta_{m,0}$.
For an index $\bk=(k_1,\ldots,k_r)$, put
\begin{equation}
    \zeta_{\HS}^*(\bk)
    :=
    \sum_{i=0}^r
    (-1)^{k_{i+1}+\cdots+k_r}
    \zeta^*(k_1,\ldots,k_i)
    \sum_{m=0}^\infty
    \zeta_m^*(k_r,\ldots,k_{i+1})t^m
    \in\ZZ\llbracket t\rrbracket.
    \label{eq:zeta_(HS)^*(bk)}
\end{equation}
The $t$-adic SMZV and its truncation are defined by
\begin{align}
    \zeta_{\HS}(\bk)
    &:=
    \zeta_{\HS}^*(\bk)\bmod\pi^2\ZZ\llbracket t\rrbracket,
\\
    \zeta_{\SS_n}(\bk)
    &:=
    \zeta_{\HS}(\bk)\bmod t^n
    \in(\ZZ/\pi^2\ZZ)\llbracket t\rrbracket/(t^n).
    \label{eq:zeta_(SS_n)(bk)=zeta_(HS)(bk)bmodt^n-in-(ZZ/pi^2ZZ)llbrackettrrbracket/(t^n)}
\end{align}

Note that the ordinary SMZVs are the values $\zeta_{\SS_1}(\bk)$,
obtained by setting $t=0$ in $\zeta_{\HS}(\bk)$.

The refined Kaneko--Zagier conjecture predicts that these two
refinements satisfy the same algebraic relations under
\begin{equation}
    \zeta_{\HA}(\bk)\longleftrightarrow
    \zeta_{\HS}(\bk),
    \qquad \pp\longleftrightarrow t.
    \label{eq:zeta_(HA)(bk)<->zeta_(HS)(bk),pp<->t}
\end{equation}
More precisely, these assignments are conjectured to induce a
topological $\Q$-algebra isomorphism from the $\pp$-adically
complete $\Q$-algebra generated by $\pp$ and all
$\zeta_{\HA}(\bk)$ onto
$(\ZZ/\pi^2\ZZ)\llbracket t\rrbracket$; for details, see
\cite[Conjecture~4.3]{OSY}.
Seki \cite[Theorem~1.5]{Seki26} showed that the refined
Kaneko--Zagier conjecture follows from the dimension and direct-sum
conjectures for MZVs and FMZVs.
In a recent preprint, OpenAI \cite[Theorem~1.2]{OpenAI26} claims
to have proved both conjectures for MZVs.
Assuming the dimension and direct-sum conjectures for MZVs,
we deduce from
\cite[Proposition~2.4 and Lemma~3.6]{Seki26} that every algebraic
relation among $t$-adic SMZVs gives rise to the corresponding
relation among $\pp$-adic FMZVs.

\subsection{Previous results}

In what follows, let $N\in\Z_{\geq0}$ unless otherwise stated.
The focus is on indices in which $1$ and $3$ occur alternately.
For a finite sequence $(c_1,\ldots,c_l)$, the notation
$(\{c_1,\ldots,c_l\}^N)$ means its $N$-fold repetition,
with $(\{c_1,\ldots,c_l\}^0):=\emptyset$.
According to their
first and last components, the alternating indices fall into the
following four cases:
\begin{equation}
    (\{1,3\}^N),
    (\{3,1\}^N),
    (\{1,3\}^N,1),
    (\{3,1\}^N,3).
    \label{eq:([1,3]^N),([3,1]^N),([1,3]^N,1),([3,1]^N,3)}
\end{equation}
Explicit evaluations in terms of Riemann zeta values (RZVs) are known
for classical MZVs associated with alternating indices; see
Borwein--Bradley--Broadhurst--Lison\v{e}k \cite{BBBL01},
Bachmann--Charlton \cite{BC20}, and
Bowman--Bradley \cite{BB03}.
See also Bachmann--Yamasaki \cite{BY18}.
This reduction phenomenon is a motivation for studying these
families.  
A representative example is
\begin{equation}
    \zeta(\{1,3\}^N)
    =4^{-N}
    \zeta(\{4\}^N)
    =
    \frac{2\pi^{4N}}{(4N+2)!};
    \label{eq:zeta([1,3]^N)=4^(-N)zeta([4]^N)=frac(2pi^(4N))((4N+2)!)}
\end{equation}
see \cite[Example~2.2]{BBBL01}.

It is natural to ask how far this reduction to RZVs persists for the coefficients of $t$-adic SMZVs.
Hirose--Murahara--Saito \cite{HMS24}
investigated, for all four cases above, which coefficients of
$t$-adic SMZVs can be expressed as polynomials in RZVs, and obtained explicit evaluations at low degrees.
In particular, for $(\{3,1\}^N)$ and $(\{1,3\}^N,1)$, they
evaluated the coefficients through degree two without reduction
modulo $\pi^2$.

For $(\{1,3\}^N)$, they explicitly evaluated the coefficient of $t$
without reduction modulo $\pi^2$.
They also conjectured a formula modulo $\pi^2$ for the coefficient
of $t^2$ for the same family, which was subsequently proved
by the author \cite{Fujita}.
\begin{theorem}[{\cite[Conjecture~1.2]{HMS24}}, {\cite{Fujita}}]
\label{thm:zeta_(S_3)([1,3]^N)}

    We have
\begin{equation}
    \begin{split}
        \zeta_{\mathcal{S}_3}(\{1,3\}^N)
        &=
        \delta_{N, 0}
        +
        \bigl(2(-4)^{-N}-4\bigr)
        \zeta^*(4N+1)t
        \\
        &\qquad
        +
        \biggl(
            -2(-4)^{-N}
            \sum_{\substack{
                    n_1,n_2\geq 0
                    \\
                    n_1+n_2=N-1
            }}
            \zeta(4n_1+3)
            \zeta(4n_2+3)
            \\
            &\qquad\qquad
            +2
            \sum_{\substack{
                    n_1,n_2\geq 0
                    \\
                    n_1+n_2=N
            }}
            ((-4)^{-n_1}-2)
            ((-4)^{-n_2}-2)
            \zeta^*(4n_1+1)
            \zeta^*(4n_2+1)
        \biggr)
        t^2.
    \end{split}
    \label{eq:zeta_(S_3)([1,3]^N)}
\end{equation}
\end{theorem}

\subsection{Main results}

The refined Kaneko--Zagier conjecture suggests finite analogues
of the evaluations obtained by Hirose--Murahara--Saito \cite{HMS24}
and the author \cite{Fujita}.
The RZVs appearing on the symmetric side are
expected to be replaced by expressions involving Bernoulli
numbers on the finite side.
For example, the sum formulas and Bowman--Bradley type formulas
of Ono--Sakurada--Seki \cite[Sections~4 and~5]{OSSFn}
exhibit this parallel.
To describe it explicitly, the notation introduced in
\cite[Section~3]{OSSFn} is adopted in the following form.
Let $n$ and $k$ be positive integers.
For each prime $p>k$, put
\begin{equation}
    B_{p,n}(k):=
    \begin{cases}
        \frac{B_{p^{n-1}(p-1)-k+1}}{k-1+p^{n-1}}\in\Q
        &(k> 1),
        \\
        0
        &(k=1).
    \end{cases}
    \label{eq:B_(p,n)(k)=frac(B_(p^(n-1)(p-1)-k+1))(k-1+p^(n-1))-in-Q(k>1),0(k=1)}
\end{equation}
Here $B_j$ denotes the $j$-th Bernoulli number.
Then $B_{p,n}(k)\in\Z_p$.

Set
\begin{equation}
    \mathfrak Z_{\AA_n}(k):=
    \bigl(B_{p,n}(k)\bmod p^n\bigr)_p\in\AA_n.
    \label{eq:mathfrakZ_(AA_n)(k)}
\end{equation}

Assuming the dimension and direct-sum conjectures for MZVs,
the following theorems can also be deduced from the corresponding
symmetric evaluations via Seki's results
\cite[Proposition~2.4 and Lemma~3.6]{Seki26} and
Lemma~\ref{lem:zeta_p^(De)(k)pcong=B_(p,n)(k)ppmod(p^n)} below.
Here we give direct and unconditional proofs using Deligne's
$p$-adic multiple zeta values.
Throughout the rest of this paper, an empty sum is understood to be zero.

\subsubsection{The case $\bk=(\{1,3\}^N)$}
The following theorem is the finite analogue of the symmetric evaluation
in Theorem~\ref{thm:zeta_(S_3)([1,3]^N)}. 
\begin{theorem}
\label{thm:zeta_(AA_3)([1,3]^N)}
    We have
\begin{equation}
    \begin{split}
        \zeta_{\AA_3}(\{1,3\}^N)
        &=\delta_{N,0}
        +
        \bigl(
            2(-4)^{-N}-4
        \bigr)
        \mathfrak Z_{\AA_3}(4N+1)\pp_3
        \\
        &\quad
        +
        \biggl(
            -2(-4)^{-N}
            \sum_{\substack{n_1,n_2\geq0\\n_1+n_2=N-1}}
            \mathfrak Z_{\AA_3}(4n_1+3)
            \mathfrak Z_{\AA_3}(4n_2+3)
            \\
            &\qquad
            +2
            \sum_{\substack{n_1,n_2\geq0\\n_1+n_2=N}}
            \bigl(
                (-4)^{-n_1}-2
            \bigr)
            \bigl(
                (-4)^{-n_2}-2
            \bigr)
            \mathfrak Z_{\AA_3}(4n_1+1)
            \mathfrak Z_{\AA_3}(4n_2+1)
        \biggr)\pp_3^2.
    \end{split}
    \label{eq:zeta_(AA_3)([1,3]^N)}
\end{equation}
\end{theorem}

Here $\delta_{N,0}$ denotes the Kronecker delta.
The evaluation of $\zeta_{\AA_2}(\{1,3\}^N)$ already follows
from the Bowman--Bradley type theorem of
Murahara--Onozuka--Seki \cite[Theorem~1.3, (1)]{MOS20}.
The theorem above gives an explicit formula for
$\zeta_{\AA_3}(\{1,3\}^N)$.

\subsubsection{The case $\bk=(\{3,1\}^N)$}
The next theorem has the same form as the symmetric evaluation
in \cite[Corollary~1.4]{HMS24}.

\begin{theorem}
\label{thm:zeta_(AA_3)([3,1]^N)}
    We have
\begin{equation}
    \begin{split}
        \zeta_{\AA_3}(\{3,1\}^N)
        &=\delta_{N,0}-2(-4)^{-N}\mathfrak Z_{\AA_3}(4N+1)\pp_3
        \\
        &\quad
        +2(-4)^{-N}
        \sum_{\substack{n_1,n_2\geq0\\n_1+n_2=2N}}
        \mathfrak Z_{\AA_3}(2n_1+1)\mathfrak Z_{\AA_3}(2n_2+1)\pp_3^2.
    \end{split}
    \label{eq:zeta_(AA_3)([3,1]^N)}
\end{equation}
\end{theorem}

\subsubsection{The case $\bk=(\{1,3\}^N,1)$}
The following theorem is the finite counterpart of
\cite[Corollary~1.6]{HMS24}.

\begin{theorem}
\label{thm:zeta_(AA_3)([1,3]^N,1)=-(-4)^(-N)mathfrakZ_(AA_3)(4N+3)pp_3^2}
    We have
\begin{equation}
    \zeta_{\AA_3}(\{1,3\}^N,1)
    =-(-4)^{-N}\mathfrak Z_{\AA_3}(4N+3)\pp_3^2.
    \label{eq:zeta_(AA_3)([1,3]^N,1)=-(-4)^(-N)mathfrakZ_(AA_3)(4N+3)pp_3^2}
\end{equation}
\end{theorem}

\subsubsection{The case $\bk=(\{3,1\}^N,3)$}
The index is unchanged by reversal and has odd weight.
Consequently, the reversal relation gives
\begin{equation}
    \zeta_{\AA_1}(\{3,1\}^N,3)=0
    \qquad(N\geq0),
    \label{eq:zeta_(AA_1)([3,1]^N,3)=0(N>=0)}
\end{equation}
in agreement with the symmetric vanishing in
\cite[Section~1.2.1]{HMS24}.

The paper is organized as follows.  Section~\ref{sec:preliminaries} introduces the
basic notation and prepares the tools needed for the proof of the main
results. Section~\ref{sec:main-proofs} proves the main theorems.
Section~\ref{sec:shifted-repeated} studies shifted repeated indices
and their evaluations in RZVs and Bernoulli numbers.

\section{Preliminaries}\label{sec:preliminaries}

\subsection{Algebraic setup}

Let $\mathfrak H:=\Q\langle x,y\rangle$ and
$\mathfrak H^1:=\Q+y\mathfrak H$.
For $k\geq1$, put $z_k:=yx^{k-1}$.
An index $(k_1,\ldots,k_r)$ corresponds to the word
$z_{k_1}\cdots z_{k_r}$, and the empty index to the empty word $1$.
The products below are $\Q$-bilinear.
For words $u,v,w \in \mathfrak H^1$ and positive integers $k,l$, the harmonic product on $\mathfrak H^1$ is determined by
\begin{align}
    1*w&=w*1=w,
    \label{eq:1*w=w*1=w}
\\
    (z_ku)*(z_lv)&=z_k(u*z_lv)+z_l(z_ku*v)+z_{k+l}(u*v).
    \label{eq:(z_ku)*(z_lv)=z_k(u*z_lv)+z_l(z_ku*v)+z_(k+l)(u*v)}
\end{align}
For words $u,v,w \in \mathfrak H$ and $a,b\in\{x,y\}$, the shuffle product on $\mathfrak H$ is determined by
\begin{align}
    1\sh w&=w\sh1=w,
    \label{eq:1SHUFFLEw=wSHUFFLE1=w}
\\
    (au)\sh(bv)&=a(u\sh bv)+b(au\sh v).
    \label{eq:(au)SHUFFLE(bv)=a(uSHUFFLEbv)+b(auSHUFFLEv)(a,b-in-[x,y])}
\end{align}

We use the following word identities to compute the generating functions
in Section~\ref{subsec:alternating-padic-series}. The first three lemmas follow from the results of
Hirose--Murahara--Saito \cite[Section~2]{HMS24}
and are stated here without proof.
The fourth lemma is a specialization of a shuffle identity of Bowman--Bradley
\cite[Theorem~4.1, (19)]{BB02}.

\begin{lemma}[{\cite[Proposition~2.1]{HMS24}}]
\label{lem:x^mz_(k_1)cdotsz_(k_r)}

For positive integers $k_1,\ldots,k_r$ and a nonnegative integer $m$, we have
\begin{equation}
    x^mz_{k_1}\cdots z_{k_r}\equiv
    (-1)^m
    \sum_{\substack{l_1,\ldots,l_r\geq0\\l_1+\cdots+l_r=m}}
    \biggl(
        \prod_{j=1}^r
        \binom{k_j+l_j-1}{l_j}
    \biggr)
    z_{k_1+l_1}\cdots z_{k_r+l_r}
    \pmod{x\sh\mathfrak H}.
    \label{eq:x^mz_(k_1)cdotsz_(k_r)}
\end{equation}
\end{lemma}

\begin{lemma}[{\cite[Lemmas~2.5--2.8]{HMS24}}]
\label{lem:sum_i(-1)^i*x(yx)^i-SHUFFLE-(yx)^(n-i)}

For a nonnegative integer $n$, we have
\begin{align}
    \sum_{i=0}^{n}
    (-1)^i x(yx)^i\sh(yx)^{n-i}
    &=
    \begin{cases}
        (-1)^{n/2}2^n x(y^2x^2)^{n/2}
        &\text{($n$ is even)},
        \\
        (-1)^{(n-1)/2}2^n y(x^2y^2)^{(n-1)/2}x^2
        &\text{($n$ is odd)},
    \end{cases}
    \label{eq:sum_(i=0)^(n)(-1)^ix(yx)^ish(yx)^(n-i)=(-1)^(n/2)2^nx(y^2x^2)^(n/2)text((niseven)),(-1)^((n-1)/2)2^ny(x^2y^2)^((n-1)/2)x^2text((nisodd)),}
\\
    \sum_{i=0}^{n}
    (-1)^i x(yx)^i\sh(xy)^{n-i}
    &=
    \begin{cases}
        (-1)^{n/2}2^n(x^2y^2)^{n/2}x,
        &\text{($n$ is even)},
        \\
        (-1)^{(n-1)/2}2^n x^2(y^2x^2)^{(n-1)/2}y,
        &\text{($n$ is odd)},
    \end{cases}
    \label{eq:sum_(i=0)^(n)(-1)^ix(yx)^ish(yx)^(n-i)=(-1)^(n/2)2^nx(y^2x^2)^(n/2)text((niseven)),(-1)^((n-1)/2)2^ny(x^2y^2)^((n-1)/2)x^2text((nisodd)),sum_(i=0)^(n)(-1)^ix(yx)^ish(xy)^(n-i)=(-1)^(n/2)2^n(x^2y^2)^(n/2)x,text((niseven)),(-1)^((n-1)/2)2^nx^2(y^2x^2)^((n-1)/2)y,text((nisodd)),}
\\
    \sum_{i=0}^{n}
    (-1)^i x(yx)^i\sh (yx)^{n-i}y
    &=
    \begin{cases}
        (-1)^{n/2}2^n
        \left(
            \begin{aligned}[c]
                &x(y^2x^2)^{n/2}y\\
                &{}+(yx^2y)^{n/2}yx
            \end{aligned}
        \right)
        &\text{($n$ is even)},
        \\
        (-1)^{(n-1)/2}2^n
        \left(
            \begin{aligned}[c]
                &-xy^2(x^2y^2)^{(n-1)/2}x\\
                &{}+y(x^2y^2)^{(n-1)/2}x^2y
            \end{aligned}
        \right)
        &\text{($n$ is odd)},
    \end{cases}
    \label{eq:sum_i(-1)^ix(yx)^iSHUFFLE(yx)^(n-i)y}
\\
    \sum_{i=0}^{n}
    (-1)^i x(yx)^i\sh x(yx)^{n-i}
    &=
    \begin{cases}
        (-1)^{n/2}2^{n+1}x^2(y^2x^2)^{n/2}
        &\text{($n$ is even)},\\
        0 &\text{($n$ is odd)}.
    \end{cases}
    \label{eq:sum_i(-1)^ix(yx)^iSHUFFLEx(yx)^(n-i)}
\end{align}
\end{lemma}

\begin{lemma}[{cf.\ \cite[proof of Lemma~2.21]{HMS24}}]
\label{lem:delta_(n,0)=sum_(i=0)^(n)(yx)^iSHUFFLE(xy)^(n-i)-sum_(i=1)^(n)(yx)^(i-1)ySHUFFLE(xy)^(n-i)x}

For a nonnegative integer $n$, we have
\begin{equation}
    \delta_{n,0}
    =
    \sum_{i=0}^{n}
    (yx)^i\sh(xy)^{n-i}
    -
    \sum_{i=1}^{n}
    (yx)^{i-1}y\sh(xy)^{n-i}x.
    \label{eq:delta_(n,0)=sum_(i=0)^(n)(yx)^iSHUFFLE(xy)^(n-i)-sum_(i=1)^(n)(yx)^(i-1)ySHUFFLE(xy)^(n-i)x}
\end{equation}
\end{lemma}

\begin{lemma}[{\cite[Theorem~4.1, (19)]{BB02}}]
\label{lem:4^n(y^2x^2)^n=sum_(j=-n)^(n)(-1)^j(yx)^(n-j)SHUFFLE(yx)^(n+j)}

For a nonnegative integer $n$, we have
\begin{equation}
    4^n(y^2x^2)^n
    =
    \sum_{j=-n}^{n}
    (-1)^j(yx)^{n-j}\sh(yx)^{n+j}.
    \label{eq:4^n(y^2x^2)^n=sum_(j=-n)^(n)(-1)^j(yx)^(n-j)SHUFFLE(yx)^(n+j)}
\end{equation}
\end{lemma}

\begin{proof}
The assertion follows from \cite[Theorem~4.1, (19)]{BB02}
by taking $m=2n$, specializing the commuting variables to
$1$ and $-1$, and replacing the letters $(a,b)$ by $(y,x)$.
\end{proof}

\subsection{Indices and shifts}

Let $\mathcal I$ be the $\Q$-vector space generated by all indices.
Via the correspondence between indices and words, the harmonic product
induces a $\Q$-bilinear product $*$ on $\mathcal I$, with the empty index
as its unit. All maps defined on indices are extended $\Q$-linearly
to $\mathcal I$.

For an index $\bk=(k_1,\ldots,k_r)$ and a nonnegative integer $m$, the $\Q$-linear map
$\sigma_m:\mathcal I\to\mathcal I$ is given by
\begin{equation}
    \sigma_m(\bk):=
    \sum_{\substack{l_1,\ldots,l_r\geq0\\l_1+\cdots+l_r=m}}
    \biggl(
        \prod_{j=1}^r
        \binom{k_j+l_j-1}{l_j}
    \biggr)
    (k_1+l_1,\ldots,k_r+l_r).
    \label{eq:sigma_m(bk)}
\end{equation}
The conventions are $\sigma_0(\emptyset)=\emptyset$ and
$\sigma_m(\emptyset)=0$ for $m>0$.
For an index $\bk$, the evaluation $\zeta^*:\mathcal I\to\ZZ$ gives
\begin{equation}
    \zeta_m^*(\bk)=\zeta^*(\sigma_m(\bk))\in\ZZ,
    \label{eq:zeta_m^*(bk)=zeta^*(sigma_m(bk))-in-ZZ(bk-in-mathcalI)}
\end{equation}
where $\zeta_m^*$ is as defined in Section~\ref{sec:introduction}.
For an index $\bk=(k_1,\ldots,k_r)$ and nonnegative integers $m$ and $n$, the $\Q$-linear map
${}_mI_n:\mathcal I\to\mathcal I$ is given by
\begin{equation}
    {}_mI_n(\bk):=
    \sum_{i=0}^r
    (-1)^{k_{i+1}+\cdots+k_r}
    \sigma_m(k_1,\ldots,k_i)*\sigma_n(k_r,\ldots,k_{i+1}).
    \label{eq:()_mI_n(bk)}
\end{equation}

The following identities will be used in the proofs of the main results.
Lemmas~\ref{lem:sigma_m(bk*bl)}--\ref{lem:sigma_1([k]^N)} are recalled without proof from
Hirose--Murahara--Saito \cite{HMS24}
and the author's earlier work \cite{Fujita}.

\begin{lemma}[{cf.\ \cite[proof of Lemma~2.3]{Fujita}}]
\label{lem:()_mI_n(k_1,ldots,k_r)=(-1)^(wt(bk))()_nI_m(k_r,ldots,k_1)}
    
    For an index $\bk=(k_1,\ldots,k_r)$ and nonnegative integers $m$ and $n$, we have
    \begin{equation}
        {}_mI_n(k_1,\ldots,k_r)
        =
        (-1)^{\wt(\bk)}
        {}_nI_m(k_r,\ldots,k_1).
    \label{eq:()_mI_n(k_1,ldots,k_r)=(-1)^(wt(bk))()_nI_m(k_r,ldots,k_1)}
\end{equation}
\end{lemma}

\begin{lemma}[{\cite[Lemmas~2.1 and~2.2]{Fujita}}]
\label{lem:sigma_m(bk*bl)}

For indices $\bk,\bl$ and a nonnegative integer $m$, we have
\begin{align}
    \sigma_m(\bk*\bl)&=
    \sum_{i=0}^m
    \sigma_i(\bk)*\sigma_{m-i}(\bl),
    \label{eq:sigma_m(bk*bl)=sum_(i=0)^msigma_i(bk)*sigma_(m-i)(bl)}
\\
    \sum_{i=0}^m
    {}_iI_{m-i}(\bk)&=
    \sigma_m({}_0I_0(\bk)).
    \label{eq:sum_(i=0)^m()_iI_(m-i)(bk)=sigma_m(()_0I_0(bk))}
\end{align}
\end{lemma}
For the first identity \eqref{eq:sigma_m(bk*bl)=sum_(i=0)^msigma_i(bk)*sigma_(m-i)(bl)} with $m=1$, see also
\cite[Lemma~2.23]{HMS24}.

\begin{lemma}[{\cite[Lemma~2.24]{HMS24}}]
\label{lem:()_0I_0([a,b]^N)=(-1)^N([a+b]^N)}

For positive odd integers $a,b$, we have
\begin{equation}
    {}_0I_0(\{a,b\}^N)=(-1)^N(\{a+b\}^N).
    \label{eq:()_0I_0([a,b]^N)=(-1)^N([a+b]^N)}
\end{equation}
\end{lemma}

\begin{lemma}[{cf.\ \cite[Lemma~2.16]{HMS24}}]
\label{lem:Ncdot([k]^N)=sum_(i=1)^N(-1)^(i-1)(ik)*([k]^(N-i))}

For a positive integer $k$, we have
\begin{equation}
    N\cdot(\{k\}^N)=
    \sum_{i=1}^N
    (-1)^{i-1}(ik)*(\{k\}^{N-i}).
    \label{eq:Ncdot([k]^N)=sum_(i=1)^N(-1)^(i-1)(ik)*([k]^(N-i))}
\end{equation}
\end{lemma}

\begin{lemma}[{cf.\ \cite[Lemma~2.16]{HMS24},
\cite[Lemma~2.5]{Fujita}}]
\label{lem:sigma_1([k]^N)}

For a positive integer $k$, we have
\begin{align}
    \sigma_1(\{k\}^N)
    &=k
    \sum_{i=0}^{N-1}
    (-1)^i(k(i+1)+1)*(\{k\}^{N-i-1}),
    \label{eq:sigma_1([k]^N)=ksum_(i=0)^(N-1)(-1)^i(k(i+1)+1)*([k]^(N-i-1))}
\\
    \sigma_2(\{k\}^N)
    &=
    \frac{(k+1)k}2
    \sum_{i=0}^{N-1}
    (-1)^i(k(i+1)+2)*(\{k\}^{N-i-1})
    \label{eq:sigma_2([k]^N)=frac(k(k+1))2sum_(i=0)^(N-1)(-1)^i(k(i+1)+2)*([k]^(N-i-1))}
\\
    &\quad+k^2
    \sum_{\substack{i,j\geq0
\\i+j\leq N-2}}
    (-1)^{i+j}(k(i+1)+1,k(j+1)+1)*(\{k\}^{N-i-j-2}).
    \label{eq:sigma_2([k]^N)=k(k+1)/2*sum_i(-1)^i(k(i+1)+2)*([k]^(N-i-1))+k^2*sum_ij}
\end{align}
\end{lemma}

\subsection{Deligne's $p$-adic multiple zeta values}\label{subsec:padic-mzvs}

In the proofs of the main theorems, we use Jarossay's formula
to express $\zeta_{<p}(\bk)$ in terms of Deligne's $p$-adic multiple zeta
values. We first recall these values and their regularizations.

Fix a prime $p$. Let
$\Phi_{\mathrm{De}}^p\in\Q_p\langle\!\langle x,y\rangle\!\rangle$
be Deligne's $p$-adic associator in \cite[Definition~2.7]{FurushoII}.
For an index $\bk=(k_1,\ldots,k_r)$, Deligne's $p$-adic MZV is defined by
\begin{equation}
    \zeta_p^{\mathrm{De}}(\bk)
    :=(-1)^r
    [x^{k_r-1}y\cdots x^{k_1-1}y]\Phi_{\mathrm{De}}^p
    \in\Q_p,
    \qquad
    \zeta_p^{\mathrm{De}}(\emptyset):=1.
    \label{eq:zeta_p^(De)(bk)=(-1)^r[x^(k_r-1)ycdotsx^(k_1-1)y]Phi_(De)^p-in-Q_p,zeta_p^(De)(empty)=1}
\end{equation}
Here $[w]\Phi_{\mathrm{De}}^p$ denotes the coefficient of the word $w$ in $\Phi_{\mathrm{De}}^p$.
This definition applies to non-admissible indices as well.

In the proof of \cite[Theorem~7.1]{FJ07},
two regularizations of these values are considered: the integral
regularization $\zeta_p^{\mathrm{De},I}(\bk;T)\in\Q_p[T]$ and the
series regularization $\zeta_p^{\mathrm{De},S}(\bk;T)\in\Q_p[T]$,
where $T$ is an indeterminate. They satisfy the shuffle and harmonic
relations, respectively. For every index $\bk$, we have
$\zeta_p^{\mathrm{De},I}(\bk;0)=\zeta_p^{\mathrm{De}}(\bk)$.
Put $\zeta_p^{\mathrm{De},*}(\bk):=\zeta_p^{\mathrm{De},S}(\bk;0)$.
If $\bk$ is admissible, both regularizations equal the constant
polynomial $\zeta_p^{\mathrm{De}}(\bk)$, so
$\zeta_p^{\mathrm{De},*}(\bk)=\zeta_p^{\mathrm{De}}(\bk)$.
In particular, $\zeta_p^{\mathrm{De},*}(\emptyset)=1$.
Both evaluations are extended $\Q$-linearly to $\mathcal I$.
By the series shuffle relation of Furusho--Jafari
\cite[Theorem~7.1]{FJ07}, for indices $\bk$ and $\bl$,
we have
\begin{equation}
    \zeta_p^{\mathrm{De},*}(\bk*\bl)
    =
    \zeta_p^{\mathrm{De},*}(\bk)\zeta_p^{\mathrm{De},*}(\bl).
    \label{eq:zeta_p^(De,*)(bk*bl)=zeta_p^(De,*)(bk)zeta_p^(De,*)(bl)(bk,bl-in-mathcalI)}
\end{equation}

By the comparison relation in the proof of
\cite[Theorem~7.1]{FJ07},
the series regularization is obtained from the integral regularization
by a $\Q_p$-linear map on $\Q_p[T]$ that fixes $1$ and $T$.
For a nonempty admissible index $\bk$, the word corresponding to
$(\bk,1)$ in $\exp(yT)\Phi_{\mathrm{De}}^p$ begins with $yx$.
Thus only $1$ and $yT$ in $\exp(yT)$ contribute to its coefficient,
so $\zeta_p^{\mathrm{De},I}(\bk,1;T)$ has degree at most one.
The comparison map therefore fixes this polynomial, and taking $T=0$ gives
\begin{equation}
    \zeta_p^{\mathrm{De},*}(\bk,1)
    =\zeta_p^{\mathrm{De}}(\bk,1).
    \label{eq:zeta_p^(De,*)(bk,1)=zeta_p^(De)(bk,1)}
\end{equation}
This also holds for $\bk=\emptyset$, since both sides are zero.
For an index $\bk$ and a nonnegative integer $m$, the shifted evaluation
$\zeta_{p,m}^{\mathrm{De}}:\mathcal I\to\Q_p$
is given by
\begin{equation}
    \zeta_{p,m}^{\mathrm{De}}(\bk)
    :=\zeta_p^{\mathrm{De}}(\sigma_m(\bk)).
    \label{eq:zeta_(p,m)^(De)(bk)=zeta_p^(De)(sigma_m(bk))}
\end{equation}
In particular, $\zeta_{p,m}^{\mathrm{De}}(\emptyset)=\delta_{m,0}$.

\begin{proposition}[Akagi--Hirose--Yasuda \cite{AHY},
Jarossay \cite{Jar15},
Chatzistamatiou \cite{Chat17}]
\label{lem:zeta_(<p)(bk)}

Let $\bk=(k_1,\ldots,k_r)$ be an index. For every prime $p$, we have
\begin{equation}
    \zeta_{<p}(\bk)=
    \sum_{m=0}^{\infty}p^m
    \sum_{i=0}^r(-1)^{k_{i+1}+\cdots+k_r}
    \zeta_p^{\mathrm{De}}(k_1,\ldots,k_i)
    \zeta_{p,m}^{\mathrm{De}}(k_r,\ldots,k_{i+1}),
    \label{eq:zeta_(<p)(bk)}
\end{equation}
where the series converges $p$-adically.

In particular, for each positive integer $n$ and all sufficiently
large primes $p$, we have
\begin{equation}
    \zeta_{<p}(\bk)\equiv
    \sum_{m=0}^{n-1}
    p^m
    \sum_{i=0}^r
    (-1)^{k_{i+1}+\cdots+k_r}
    \zeta_p^{\mathrm{De}}(k_1,\ldots,k_i)
    \zeta_{p,m}^{\mathrm{De}}(k_r,\ldots,k_{i+1})
    \pmod{p^n}.
    \label{eq:zeta_(<p)(bk)-step2}
\end{equation}
\end{proposition}

Note that the congruence \eqref{eq:zeta_(<p)(bk)-step2} follows from the integrality result of
Chatzistamatiou \cite{Chat17};
see also the proof of \cite[Proposition~2.3]{Seki26}.

\begin{remark}
\label{rem:zeta_p^(De)(2k)=0}
    The expansion in Proposition~\ref{lem:zeta_(<p)(bk)}
    has the same sum over cuts as the defining formula
    \eqref{eq:zeta_(HS)^*(bk)} for $\zeta_{\HS}^*(\bk)$.
    On the symmetric side, $\zeta(2k)\equiv0\pmod{\pi^2\ZZ}$ for every
    positive integer $k$. The corresponding values on the
    $p$-adic side vanish in $\Q_p$ by
    \cite[Examples~2.10(1) and Section~3.3]{FurushoII}.
    Thus, for every positive integer $k$, we have
    $ \zeta_p^{\mathrm{De}}(2k)=0$.
\end{remark}

\begin{corollary}
\label{cor:zeta_p^(De)([2k]^N)=delta_(N,0)}
For a positive integer $k$, we have
\begin{equation}
    \zeta_p^{\mathrm{De}}(\{2k\}^N)=\delta_{N,0}.
    \label{eq:zeta_p^(De)([2k]^N)=delta_(N,0)}
\end{equation}
\end{corollary}
\begin{proof}
For $N=0$, the assertion follows from $\zeta_p^{\mathrm{De}}(\emptyset)=1$.
Suppose $N\geq1$.
For the index $(\{2k\}^N)$, all indices in the harmonic products in
Lemma~\ref{lem:Ncdot([k]^N)=sum_(i=1)^N(-1)^(i-1)(ik)*([k]^(N-i))} are admissible or empty.
Applying $\zeta_p^{\mathrm{De}}$ gives
\begin{equation}
    N\zeta_p^{\mathrm{De}}(\{2k\}^N)
    =\sum_{i=1}^N(-1)^{i-1}\zeta_p^{\mathrm{De}}(2ki)
        \zeta_p^{\mathrm{De}}(\{2k\}^{N-i})=0,
    \label{eq:Nzeta_p^(De)([2k]^N)=sum_(i=1)^N(-1)^(i-1)zeta_p^(De)(2ki)zeta_p^(De)([2k]^(N-i))=0}
\end{equation}
since $\zeta_p^{\mathrm{De}}(2ki)=0$ for every $i\geq1$.
\end{proof}
\begin{remark}
\label{rem:zeta_p^(De)(()_mI_n(bk))=zeta_p^(De,*)(()_mI_n(bk))}
    
    Let $\bk$ be an index in one of the four alternating families.
    At each cut, each factor has at most one trailing $1$, and at least one
    factor is admissible. These properties are preserved under
    shifts, since each component can only increase.
    Thus every index in their harmonic product has
    at most one trailing $1$.

    By \eqref{eq:zeta_p^(De,*)(bk,1)=zeta_p^(De)(bk,1)}, $\zeta_p^{\mathrm{De}}$ and
    $\zeta_p^{\mathrm{De},*}$ agree on each such index.
    Hence, for nonnegative integers $m$ and $n$, we have
    \begin{equation}
        \zeta_p^{\mathrm{De}}({}_mI_n(\bk))
        =
        \zeta_p^{\mathrm{De},*}({}_mI_n(\bk)).
    \label{eq:zeta_p^(De)(()_mI_n(bk))=zeta_p^(De,*)(()_mI_n(bk))}
\end{equation}

    Applying the harmonic product relation \eqref{eq:zeta_p^(De,*)(bk*bl)=zeta_p^(De,*)(bk)zeta_p^(De,*)(bl)(bk,bl-in-mathcalI)}
    to the expansion in Proposition~\ref{lem:zeta_(<p)(bk)}, we obtain
    \begin{equation}
        \zeta_{<p}(\bk)\equiv
        \sum_{m=0}^{n-1}
        p^m
        \zeta_p^{\mathrm{De},*}({}_0I_m(\bk))
        \pmod{p^n}
    \label{eq:zeta_(<p)(bk)cong=sum_(m=0)^(n-1)p^mzeta_p^(De,*)(()_0I_m(bk))pmod(p^n)}
\end{equation}
    for every positive integer $n$ and all sufficiently large primes $p$.
\end{remark}

The corresponding word evaluation
$Z_p^{\mathrm{De}}:\mathfrak H^1\to\Q_p$
is given by
\begin{equation}
    Z_p^{\mathrm{De}}(z_{k_1}\cdots z_{k_r})
    =\zeta_p^{\mathrm{De}}(k_1,\ldots,k_r).
    \label{eq:Z_p^(De)(z_(k_1)cdotsz_(k_r))}
\end{equation}
It takes the value $1$ at the empty word, and
$Z_p^{\mathrm{De}}(y)=0$.
To evaluate words of the form $x^mz_{k_1}\cdots z_{k_r}$ below,
we extend $Z_p^{\mathrm{De}}$ to $\mathfrak H$ as an algebra homomorphism
with respect to the shuffle product, with $Z_p^{\mathrm{De}}(x)=0$.
We use the same notation for this extension.
Thus, for all $u,v\in\mathfrak H$, we have
\begin{equation}
    \begin{split}
        Z_p^{\mathrm{De}}(u\sh v)
        &=Z_p^{\mathrm{De}}(u)Z_p^{\mathrm{De}}(v).
    \end{split}
    \label{eq:Z_p^(De)(uSHUFFLEv)=Z_p^(De)(u)Z_p^(De)(v)}
\end{equation}

Let $\tau$ be the $\Q$-linear anti-automorphism on $\mathfrak H$
determined by $\tau(x)=y$ and $\tau(y)=x$.

\begin{proposition}[{\cite[Section~7.1]{Unver13}, cf.\ \cite[Proposition~3.1]{FurushoII}}]
\label{lem:Z_p^(De)(tau(w))=Z_p^(De)(w)}
For every $w\in\mathfrak H$, we have
\begin{equation}
    Z_p^{\mathrm{De}}(\tau(w))=Z_p^{\mathrm{De}}(w).
    \label{eq:Z_p^(De)(tau(w))=Z_p^(De)(w)(w-in-mathfrakH)}
\end{equation}
\end{proposition}

\begin{lemma}[{cf.\ \cite[Proposition~2.2]{HMS24}}]
\label{lem:zeta_(p,m)^(De)(bk)=(-1)^mZ_p^(De)(x^mz_(k_1)cdotsz_(k_r))}

For an index $\bk=(k_1,\ldots,k_r)$ and a nonnegative integer $m$, we have
\begin{equation}
    \zeta_{p,m}^{\mathrm{De}}(\bk)=(-1)^mZ_p^{\mathrm{De}}(x^mz_{k_1}\cdots z_{k_r}).
    \label{eq:zeta_(p,m)^(De)(bk)=(-1)^mZ_p^(De)(x^mz_(k_1)cdotsz_(k_r))}
\end{equation}
\end{lemma}
\begin{proof}
By the shuffle relation and $Z_p^{\mathrm{De}}(x)=0$, we have
\begin{equation}
    Z_p^{\mathrm{De}}(x\sh w)
    =Z_p^{\mathrm{De}}(x)Z_p^{\mathrm{De}}(w)=0
    \qquad(w\in\mathfrak H).
    \label{eq:Z_p^(De)(xSHUFFLEw)=Z_p^(De)(x)Z_p^(De)(w)=0(w-in-mathfrakH)}
\end{equation}
Applying $Z_p^{\mathrm{De}}$ to Lemma~\ref{lem:x^mz_(k_1)cdotsz_(k_r)}
therefore gives the formula for nonempty indices.
For the empty index, the formula follows from
$Z_p^{\mathrm{De}}(1)=1$ and
$m!Z_p^{\mathrm{De}}(x^m)=Z_p^{\mathrm{De}}(x)^m=0$ for $m\geq1$.
\end{proof}

\begin{lemma}
\label{lem:zeta_(p,1)^(De)([k]^N)}

For a positive even integer $k$, we have
\begin{align}
    \zeta_{p,1}^{\mathrm{De}}(\{k\}^N)
    &=-k(-1)^N\zeta_p^{\mathrm{De}}(kN+1),
    \label{eq:zeta_(p,1)^(De)([k]^N)=-k(-1)^Nzeta_p^(De)(kN+1)}
\\
    \zeta_{p,2}^{\mathrm{De}}(\{k\}^N)
    &=\frac{k^2}{2}(-1)^N
    \sum_{\substack{i,j\geq0
\\i+j=N-2}}
    \zeta_p^{\mathrm{De}}\bigl(k(i+1)+1\bigr)
    \zeta_p^{\mathrm{De}}\bigl(k(j+1)+1\bigr).
    \label{eq:zeta_(p,2)^De([k]^N)=k^2/2*(-1)^N*sum_ij(zeta_p^De(k(i+1)+1)zeta_p^De(k(j+1)+1))}
\end{align}
\end{lemma}

\begin{proof}
Suppose $N\geq1$.
When we apply $\zeta_p^{\mathrm{De}}$ to \eqref{eq:sigma_1([k]^N)=ksum_(i=0)^(N-1)(-1)^i(k(i+1)+1)*([k]^(N-i-1))}
in Lemma~\ref{lem:sigma_1([k]^N)}, only the term $i=N-1$
remains by Corollary~\ref{cor:zeta_p^(De)([2k]^N)=delta_(N,0)}. 
This implies \eqref{eq:zeta_(p,1)^(De)([k]^N)=-k(-1)^Nzeta_p^(De)(kN+1)}.

Applying $\zeta_p^{\mathrm{De}}$ to \eqref{eq:sigma_2([k]^N)=k(k+1)/2*sum_i(-1)^i(k(i+1)+2)*([k]^(N-i-1))+k^2*sum_ij}
in Lemma~\ref{lem:sigma_1([k]^N)},
we see that the first term vanishes since
$k(i+1)+2$ is even. 
In the double sum, only the terms with $i+j=N-2$
remain. Hence we have 
\begin{equation}
    \zeta_{p,2}^{\mathrm{De}}(\{k\}^N)
    =k^2(-1)^N\sum_{\substack{i,j\geq0\\i+j=N-2}}
        \zeta_p^{\mathrm{De}}\bigl(k(i+1)+1,k(j+1)+1\bigr).
    \label{eq:zeta_(p,2)^(De)([k]^N)=k^2(-1)^Nsum_(substack(i,j>=0i+j=N-2))zeta_p^(De)(k(i+1)+1,k(j+1)+1)}
\end{equation}
By the harmonic relation and $\zeta_p^{\mathrm{De}}(k(i+j+2)+2)=0$,
we have
\begin{equation}
    \begin{split}
        &\zeta_p^{\mathrm{De}}\bigl(k(i+1)+1\bigr)
         \zeta_p^{\mathrm{De}}\bigl(k(j+1)+1\bigr)\\
        &\quad=\zeta_p^{\mathrm{De}}\bigl(k(i+1)+1,k(j+1)+1\bigr)
        +\zeta_p^{\mathrm{De}}\bigl(k(j+1)+1,k(i+1)+1\bigr).
    \end{split}
    \label{eq:zeta_p^(De)(k(i+1)+1)zeta_p^(De)(k(j+1)+1)}
\end{equation}
The two terms on the right have the same sum over $i+j=N-2$ by symmetry.
This gives the factor $k^2/2$. 
For $N=0$, 
\eqref{eq:zeta_(p,1)^(De)([k]^N)=-k(-1)^Nzeta_p^(De)(kN+1)}
and 
\eqref{eq:zeta_(p,2)^De([k]^N)=k^2/2*(-1)^N*sum_ij(zeta_p^De(k(i+1)+1)zeta_p^De(k(j+1)+1))}
follow from the empty index conventions and $\zeta_p^{\mathrm{De}}(1)=0$.
\end{proof}

\subsection{Generating functions for Deligne's \texorpdfstring{$p$}{p}-adic MZVs at alternating indices}\label{subsec:alternating-padic-series}

We now study the generating functions for Deligne's $p$-adic multiple zeta values
at indices in which $1$ and $3$ occur alternately.
The proof uses the word identities and the formulas for repeated indices from the preceding subsections.
Let $u$ be an indeterminate, and set

\begin{equation}
    F_\pm=F_\pm(u):=
    \sum_{j=0}^\infty
    (\pm2)^{-j}
    \zeta_p^{\mathrm{De}}(2j+1)u^{2j+1}
    \in\Q_p\llbracket u\rrbracket.
    \label{eq:F_pm=F_pm(u)=sum_(j>=0)(pm2)^(-j)zeta_p^(De)(2j+1)u^(2j+1)-in-Q_pllbracketurrbracket}
\end{equation}

\begin{proposition}[{cf.\ \cite[Lemmas~2.9--2.12, 2.15, 2.19, 2.20, and~2.22]{HMS24}}]
\label{lem:sum_N(-1)^N*zeta_p^De([1,3]^N)*u^(4N)=1-and-shifted-series}

We have
\begin{align}
    \sum_{N=0}^\infty
    (-1)^N
    \zeta_p^{\mathrm{De}}(\{1,3\}^N)u^{4N}&=1,
    \label{eq:sum_(N=0)^-in-fty(-1)^Nzeta_p^(De)([1,3]^N)u^(4N)=1}
\\
    \sum_{N=0}^\infty
    (-1)^N
    \zeta_p^{\mathrm{De}}(\{3,1\}^N)u^{4N}
    &=1-F_+^2+F_-^2,
    \label{eq:sum_(N=0)^-in-fty(-1)^Nzeta_p^(De)([3,1]^N)u^(4N)=1-F_+^2+F_-^2}
\\
    \sum_{N=0}^\infty
    (-1)^N
    \zeta_p^{\mathrm{De}}(\{1,3\}^N,1)u^{4N+1}
    &=F_++F_-,
    \label{eq:sum_(N=0)^-in-fty(-1)^Nzeta_p^(De)([1,3]^N,1)u^(4N+1)=F_++F_-}
\\
    \sum_{N=0}^\infty
    (-1)^N
    \zeta_p^{\mathrm{De}}(\{3,1\}^N,3)u^{4N+3}
    &=F_+-F_-,
    \label{eq:sum_(N=0)^-in-fty(-1)^Nzeta_p^(De)([3,1]^N,3)u^(4N+3)=F_+-F_-}
\\
    \sum_{N=0}^\infty
    (-1)^N
    \zeta_{p,1}^{\mathrm{De}}(\{1,3\}^N)u^{4N+1}
    &=-(F_++F_-),
    \label{eq:sum_(N=0)^-in-fty(-1)^Nzeta_(p,1)^(De)([1,3]^N)u^(4N+1)=-(F_++F_-)}
\\
    \sum_{N=0}^\infty
    (-1)^N
    \zeta_{p,1}^{\mathrm{De}}(\{1,3\}^N,1)u^{4N+2}
    &=-(F_++F_-)^2,
    \label{eq:sum_(N=0)^-in-fty(-1)^Nzeta_(p,1)^(De)([1,3]^N,1)u^(4N+2)=-(F_++F_-)^2}
\\
    \sum_{N=0}^\infty
    (-1)^N
    \zeta_{p,2}^{\mathrm{De}}(\{1,3\}^N)u^{4N+2}
    &=2F_+F_-,
    \label{eq:sum_(N=0)^-in-fty(-1)^Nzeta_(p,2)^(De)([1,3]^N)u^(4N+2)=2F_+F_-}
\\
    \sum_{N=0}^\infty
    (-1)^N
    \zeta_{p,2}^{\mathrm{De}}(\{1,3\}^N,1)u^{4N+3}
    &=F_+-F_-+2F_+F_-(F_++F_-).
    \label{eq:sum_(N=0)^-in-fty(-1)^Nzeta_(p,2)^(De)([1,3]^N,1)u^(4N+3)=F_+-F_-+2F_+F_-(F_++F_-)}
\end{align}
\end{proposition}

\begin{proof}
We first evaluate the generating function for $\zeta_p^{\mathrm{De}}(\{1,3\}^N)$.
By Corollary~\ref{cor:zeta_p^(De)([2k]^N)=delta_(N,0)}, we have
\begin{equation}
    Z_p^{\mathrm{De}}((yx)^d)
    =\zeta_p^{\mathrm{De}}(\{2\}^d)
    =\delta_{d,0}
    \qquad(d\geq0).
    \label{eq:Z_p^(De)((yx)^d)=zeta_p^(De)([2]^d)=delta_(d,0)(d>=0)}
\end{equation}
Applying $Z_p^{\mathrm{De}}$ to
Lemma~\ref{lem:4^n(y^2x^2)^n=sum_(j=-n)^(n)(-1)^j(yx)^(n-j)SHUFFLE(yx)^(n+j)} therefore gives
\begin{equation}
    4^N\zeta_p^{\mathrm{De}}(\{1,3\}^N)
    =\sum_{j=-N}^{N}
    (-1)^j\delta_{N-j,0}\delta_{N+j,0}
    =\delta_{N,0}.
    \label{eq:4^Nzeta_p^(De)([1,3]^N)=sum_(j=-N)^(N)(-1)^jdelta_(N-j,0)delta_(N+j,0)=delta_(N,0)}
\end{equation}
This proves \eqref{eq:sum_(N=0)^-in-fty(-1)^Nzeta_p^(De)([1,3]^N)u^(4N)=1}.

For the remaining identities, we need two auxiliary generating functions, one for $\zeta_{p,1}^{\mathrm{De}}(\{2\}^d)$ and one for $Z_p^{\mathrm{De}}((xy)^d)$.
Lemma~\ref{lem:zeta_(p,1)^(De)([k]^N)} gives
\begin{equation}
    \begin{split}
        \sum_{d=0}^{\infty}
        (\pm2)^{-d}
        \zeta_{p,1}^{\mathrm{De}}(\{2\}^d)u^{2d+1}
        &=-2F_\mp.
    \end{split}
    \label{eq:sum_(d=0)^(infty)(pm2)^(-d)zeta_(p,1)^(mathrm(De))([2]^d)u^(2d+1)=-2sum_(d=0)^(infty)(mp2)^(-d)zeta_p^(mathrm(De))(2d+1)u^(2d+1)=-2F_mp.}
\end{equation}

By $\tau((yx)^dy)=x(yx)^d$ and Lemma~\ref{lem:zeta_(p,m)^(De)(bk)=(-1)^mZ_p^(De)(x^mz_(k_1)cdotsz_(k_r))}, we have
\begin{equation}
    \begin{split}
        Z_p^{\mathrm{De}}((yx)^dy)
        &=-\zeta_{p,1}^{\mathrm{De}}(\{2\}^d).
    \end{split}
    \label{eq:Z_p^(De)((yx)^dy)=Z_p^(De)(x(yx)^d)=-zeta_(p,1)^(De)([2]^d)}
\end{equation}
Applying $Z_p^{\mathrm{De}}$ to
Lemma~\ref{lem:delta_(n,0)=sum_(i=0)^(n)(yx)^iSHUFFLE(xy)^(n-i)-sum_(i=1)^(n)(yx)^(i-1)ySHUFFLE(xy)^(n-i)x} now yields
\begin{equation}
    Z_p^{\mathrm{De}}((xy)^d)
    =\delta_{d,0}
    +\sum_{i=1}^{d}
    \zeta_{p,1}^{\mathrm{De}}(\{2\}^{i-1})
    \zeta_{p,1}^{\mathrm{De}}(\{2\}^{d-i}).
    \label{eq:Z_p^(De)((xy)^d)=delta_(d,0)+sum_(i=1)^(d)zeta_(p,1)^(De)([2]^(i-1))zeta_(p,1)^(De)([2]^(d-i))}
\end{equation}
Thus, by \eqref{eq:sum_(d=0)^(infty)(pm2)^(-d)zeta_(p,1)^(mathrm(De))([2]^d)u^(2d+1)=-2sum_(d=0)^(infty)(mp2)^(-d)zeta_p^(mathrm(De))(2d+1)u^(2d+1)=-2F_mp.},
\begin{equation}
    \begin{split}
        \sum_{d=0}^{\infty}
        (\pm2)^{-d}Z_p^{\mathrm{De}}((xy)^d)u^{2d}
        &=1\pm\frac12
        \biggl(
            \sum_{d=0}^{\infty}
            (\pm2)^{-d}
            \zeta_{p,1}^{\mathrm{De}}(\{2\}^d)u^{2d+1}
        \biggr)^2\\
        &=1\pm2F_\mp^2.
    \end{split}
    \label{eq:sum_(d=0)^(infty)(pm2)^(-d)Z_p^(mathrm(De))((xy)^d)u^(2d)=1pmfrac12(sum_(d=0)^(infty)(pm2)^(-d)zeta_(p,1)^(mathrm(De))([2]^d)u^(2d+1))^2=1pm2F_mp^2.}
\end{equation}

We now consider $(\{1,3\}^N,1)$ and $(\{3,1\}^N,3)$ together.
Applying $Z_p^{\mathrm{De}}$ to \eqref{eq:sum_(i=0)^(n)(-1)^ix(yx)^ish(yx)^(n-i)=(-1)^(n/2)2^nx(y^2x^2)^(n/2)text((niseven)),(-1)^((n-1)/2)2^ny(x^2y^2)^((n-1)/2)x^2text((nisodd)),} in
Lemma~\ref{lem:sum_i(-1)^i*x(yx)^i-SHUFFLE-(yx)^(n-i)}, we obtain on the left-hand side
\begin{equation}
    \begin{split}
        &\sum_{i=0}^{d}
        (-1)^i
        Z_p^{\mathrm{De}}(x(yx)^i)
        Z_p^{\mathrm{De}}((yx)^{d-i})\\
        &\qquad=(-1)^{d+1}
        \zeta_{p,1}^{\mathrm{De}}(\{2\}^d)
        =2\zeta_p^{\mathrm{De}}(2d+1).
    \end{split}
    \label{eq:sum_(i=0)^(d)(-1)^iZ_p^(mathrm(De))(x(yx)^i)Z_p^(mathrm(De))((yx)^(d-i))=(-1)^(d+1)zeta_(p,1)^(mathrm(De))([2]^d)=2zeta_p^(mathrm(De))(2d+1).}
\end{equation}
Since $\tau(x(y^2x^2)^N)=(y^2x^2)^Ny$, the cases $d=2N$ and $d=2N+1$ give, respectively,
\begin{align}
    (-4)^N\zeta_p^{\mathrm{De}}(\{1,3\}^N,1)
    &=2\zeta_p^{\mathrm{De}}(4N+1),
    \label{eq:(-4)^Nzeta_p^(De)([1,3]^N,1)=2zeta_p^(De)(4N+1)}
\\
    2(-4)^N\zeta_p^{\mathrm{De}}(\{3,1\}^N,3)
    &=2\zeta_p^{\mathrm{De}}(4N+3).
    \label{eq:2(-4)^Nzeta_p^(De)([3,1]^N,3)=2zeta_p^(De)(4N+3)}
\end{align}
The definition of $F_\pm$ then gives
\eqref{eq:sum_(N=0)^-in-fty(-1)^Nzeta_p^(De)([1,3]^N,1)u^(4N+1)=F_++F_-} and \eqref{eq:sum_(N=0)^-in-fty(-1)^Nzeta_p^(De)([3,1]^N,3)u^(4N+3)=F_+-F_-}.
Moreover, we have
\begin{equation}
    \begin{split}
        \zeta_{p,1}^{\mathrm{De}}(\{1,3\}^N)
        &=-Z_p^{\mathrm{De}}(x(y^2x^2)^N)\\
        &=-\zeta_p^{\mathrm{De}}(\{1,3\}^N,1).
    \end{split}
    \label{eq:zeta_(p,1)^(De)([1,3]^N)=-Z_p^(De)(x(y^2x^2)^N)=-Z_p^(De)((y^2x^2)^Ny)=-zeta_p^(De)([1,3]^N,1)}
\end{equation}
Combining this identity with \eqref{eq:sum_(N=0)^-in-fty(-1)^Nzeta_p^(De)([1,3]^N,1)u^(4N+1)=F_++F_-}, we obtain \eqref{eq:sum_(N=0)^-in-fty(-1)^Nzeta_(p,1)^(De)([1,3]^N)u^(4N+1)=-(F_++F_-)}.

We next compute the generating function for $\zeta_{p,2}^{\mathrm{De}}(\{1,3\}^N)$.
Applying $Z_p^{\mathrm{De}}$ to
\eqref{eq:sum_i(-1)^ix(yx)^iSHUFFLEx(yx)^(n-i)} gives
\begin{equation}
    \begin{split}
        &\sum_{i=0}^{2N}
        (-1)^i
        \zeta_{p,1}^{\mathrm{De}}(\{2\}^i)
        \zeta_{p,1}^{\mathrm{De}}(\{2\}^{2N-i})\\
        &\qquad=2(-4)^N
        \zeta_{p,2}^{\mathrm{De}}(\{1,3\}^N).
    \end{split}
    \label{eq:sum_(i=0)^(2N)(-1)^izeta_(p,1)^(mathrm(De))([2]^i)zeta_(p,1)^(mathrm(De))([2]^(2N-i))=2(-4)^Nzeta_(p,2)^(mathrm(De))([1,3]^N).}
\end{equation}
For odd $d$, the sum
\begin{equation}
    \sum_{i=0}^{d}
    (-1)^i
    \zeta_{p,1}^{\mathrm{De}}(\{2\}^i)
    \zeta_{p,1}^{\mathrm{De}}(\{2\}^{d-i})
    \label{eq:sum_(i=0)^(d)(-1)^izeta_(p,1)^(De)([2]^i)zeta_(p,1)^(De)([2]^(d-i))}
\end{equation}
is zero, as is seen by replacing $i$ by $d-i$.
Hence \eqref{eq:sum_(d=0)^(infty)(pm2)^(-d)zeta_(p,1)^(mathrm(De))([2]^d)u^(2d+1)=-2sum_(d=0)^(infty)(mp2)^(-d)zeta_p^(mathrm(De))(2d+1)u^(2d+1)=-2F_mp.} and
\eqref{eq:sum_(i=0)^(2N)(-1)^izeta_(p,1)^(mathrm(De))([2]^i)zeta_(p,1)^(mathrm(De))([2]^(2N-i))=2(-4)^Nzeta_(p,2)^(mathrm(De))([1,3]^N).} imply
\begin{equation}
    \begin{split}
        &2\sum_{N=0}^{\infty}
        (-1)^N
        \zeta_{p,2}^{\mathrm{De}}(\{1,3\}^N)u^{4N+2}\\
        &\qquad=
        \biggl(
            \sum_{i=0}^{\infty}
            (-2)^{-i}
            \zeta_{p,1}^{\mathrm{De}}(\{2\}^i)u^{2i+1}
        \biggr)
        \biggl(
            \sum_{j=0}^{\infty}
            2^{-j}
            \zeta_{p,1}^{\mathrm{De}}(\{2\}^j)u^{2j+1}
        \biggr)\\
        &\qquad=4F_+F_-.
    \end{split}
    \label{eq:2*sum_N(-1)^N*zeta_(p,2)^De([1,3]^N,1)*u^(4N+3)}
\end{equation}
This proves \eqref{eq:sum_(N=0)^-in-fty(-1)^Nzeta_(p,2)^(De)([1,3]^N)u^(4N+2)=2F_+F_-}.

To prove \eqref{eq:sum_(N=0)^-in-fty(-1)^Nzeta_p^(De)([3,1]^N)u^(4N)=1-F_+^2+F_-^2} and
\eqref{eq:sum_(N=0)^-in-fty(-1)^Nzeta_(p,1)^(De)([1,3]^N,1)u^(4N+2)=-(F_++F_-)^2}, first note that, for $d\geq1$,
expanding the first letter in each shuffle product gives
\begin{equation}
    \begin{split}
        &\sum_{i=0}^{d}
        (-1)^i(yx)^i\sh(xy)^{d-i}\\
        &\qquad=-y\sum_{i=0}^{d-1}
        (-1)^i x(yx)^i\sh(xy)^{d-1-i}\\
        &\qquad\quad+
        (-1)^{d-1}x\sum_{i=0}^{d-1}
        (-1)^i y(xy)^i\sh(yx)^{d-1-i}.
    \end{split}
    \label{eq:sum_(i=0)^(d)(-1)^i(yx)^ish(xy)^(d-i)=-ysum_(i=0)^(d-1)(-1)^ix(yx)^ish(xy)^(d-1-i)+(-1)^(d-1)xsum_(i=0)^(d-1)(-1)^iy(xy)^ish(yx)^(d-1-i).}
\end{equation}
Using \eqref{eq:sum_(i=0)^(n)(-1)^ix(yx)^ish(yx)^(n-i)=(-1)^(n/2)2^nx(y^2x^2)^(n/2)text((niseven)),(-1)^((n-1)/2)2^ny(x^2y^2)^((n-1)/2)x^2text((nisodd)),sum_(i=0)^(n)(-1)^ix(yx)^ish(xy)^(n-i)=(-1)^(n/2)2^n(x^2y^2)^(n/2)x,text((niseven)),(-1)^((n-1)/2)2^nx^2(y^2x^2)^((n-1)/2)y,text((nisodd)),} in
Lemma~\ref{lem:sum_i(-1)^i*x(yx)^i-SHUFFLE-(yx)^(n-i)}, also with $x$ and $y$
interchanged, we obtain
\begin{equation}
    \begin{split}
        &\sum_{i=0}^{2N}
        (-1)^i(yx)^i\sh(xy)^{2N-i}\\
        &\qquad=(-1)^N2^{2N-1}
        \bigl((yx^2y)^N+(xy^2x)^N\bigr)
        \qquad(N\geq1),
    \end{split}
    \label{eq:sum_(i=0)^(2N)(-1)^i(yx)^iSHUFFLE(xy)^(2N-i)=(-1)^N2^(2N-1)((yx^2y)^N+(xy^2x)^N)(N>=1)}
\end{equation}
and
\begin{equation}
    \begin{split}
        &\sum_{i=0}^{2N+1}
        (-1)^i(yx)^i\sh(xy)^{2N+1-i}\\
        &\qquad=(-4)^N
        \bigl(x(y^2x^2)^Ny-y(x^2y^2)^Nx\bigr)
        \qquad(N\geq0).
    \end{split}
    \label{eq:sum_(i=0)^(2N+1)(-1)^i(yx)^iSHUFFLE(xy)^(2N+1-i)=(-4)^N(x(y^2x^2)^Ny-y(x^2y^2)^Nx)(N>=0)}
\end{equation}
Since
\begin{equation}
    \tau((yx^2y)^N)=(xy^2x)^N,
    \label{eq:tau((yx^2y)^N)=(xy^2x)^N}
\end{equation}
applying $Z_p^{\mathrm{De}}$ gives
\begin{align}
    Z_p^{\mathrm{De}}((xy)^{2N})
    &=(-4)^N\zeta_p^{\mathrm{De}}(\{3,1\}^N),
    \label{eq:Z_p^(De)((xy)^(2N))=(-4)^Nzeta_p^(De)([3,1]^N)}
\\
    Z_p^{\mathrm{De}}((xy)^{2N+1})
    &=-(-4)^N
    \bigl(
        \zeta_{p,1}^{\mathrm{De}}(\{1,3\}^N,1)
        +\zeta_p^{\mathrm{De}}(\{3,1\}^N,2)
    \bigr).
    \label{eq:Z_p^(De)((xy)^(2N+1))=-(-4)^N(zeta_(p,1)^(De)([1,3]^N,1)+zeta_p^(De)([3,1]^N,2))}
\end{align}
The first equality also holds for $N=0$.
Taking the terms with even $d$ in
\eqref{eq:sum_(d=0)^(infty)(pm2)^(-d)Z_p^(mathrm(De))((xy)^d)u^(2d)=1pmfrac12(sum_(d=0)^(infty)(pm2)^(-d)zeta_(p,1)^(mathrm(De))([2]^d)u^(2d+1))^2=1pm2F_mp^2.}, we have
\begin{equation}
    \begin{split}
        \sum_{N=0}^{\infty}
        (-1)^N\zeta_p^{\mathrm{De}}(\{3,1\}^N)u^{4N}
        &=\frac12
        \bigl((1+2F_-^2)+(1-2F_+^2)\bigr)\\
        &=1-F_+^2+F_-^2.
    \end{split}
    \label{eq:sum_(N=0)^(-in-fty)(-1)^Nzeta_p^(De)([3,1]^N)u^(4N)=frac12((1+2F_-^2)+(1-2F_+^2))=1-F_+^2+F_-^2}
\end{equation}
This proves \eqref{eq:sum_(N=0)^-in-fty(-1)^Nzeta_p^(De)([3,1]^N)u^(4N)=1-F_+^2+F_-^2}.

To isolate $\zeta_{p,1}^{\mathrm{De}}(\{1,3\}^N,1)$, we use two identities in which $\zeta_p^{\mathrm{De}}(\{3,1\}^N,2)$ occurs.
The terms with odd $d$ in
\eqref{eq:sum_(d=0)^(infty)(pm2)^(-d)Z_p^(mathrm(De))((xy)^d)u^(2d)=1pmfrac12(sum_(d=0)^(infty)(pm2)^(-d)zeta_(p,1)^(mathrm(De))([2]^d)u^(2d+1))^2=1pm2F_mp^2.}
give the first identity.
\begin{equation}
    \begin{split}
        &\sum_{N=0}^{\infty}
        (-1)^N
        \bigl(
            \zeta_{p,1}^{\mathrm{De}}(\{1,3\}^N,1)
            +\zeta_p^{\mathrm{De}}(\{3,1\}^N,2)
        \bigr)u^{4N+2}\\
        &\qquad=-2(F_+^2+F_-^2).
    \end{split}
    \label{eq:sum_(N=0)^(infty)(-1)^Nbigl(zeta_(p,1)^(mathrm(De))([1,3]^N,1)+zeta_p^(mathrm(De))([3,1]^N,2)bigr)u^(4N+2)=-2(F_+^2+F_-^2).}
\end{equation}

On the other hand, applying $Z_p^{\mathrm{De}}$ to
\eqref{eq:sum_i(-1)^ix(yx)^iSHUFFLE(yx)^(n-i)y}, and using
\eqref{eq:Z_p^(De)((yx)^dy)=Z_p^(De)(x(yx)^d)=-zeta_(p,1)^(De)([2]^d)}, gives
\begin{equation}
    \begin{split}
        &\sum_{i=0}^{2N}
        (-1)^i
        \zeta_{p,1}^{\mathrm{De}}(\{2\}^i)
        \zeta_{p,1}^{\mathrm{De}}(\{2\}^{2N-i})\\
        &\qquad=(-4)^N
        \bigl(
            -\zeta_{p,1}^{\mathrm{De}}(\{1,3\}^N,1)
            +\zeta_p^{\mathrm{De}}(\{3,1\}^N,2)
        \bigr).
    \end{split}
    \label{eq:sum_(i=0)^(2N)(-1)^izeta_(p,1)^(mathrm(De))([2]^i)zeta_(p,1)^(mathrm(De))([2]^(2N-i))=(-4)^Nbigl(-zeta_(p,1)^(mathrm(De))([1,3]^N,1)+zeta_p^(mathrm(De))([3,1]^N,2)bigr).}
\end{equation}
Taking the same Cauchy product as above and using
\eqref{eq:sum_(d=0)^(infty)(pm2)^(-d)zeta_(p,1)^(mathrm(De))([2]^d)u^(2d+1)=-2sum_(d=0)^(infty)(mp2)^(-d)zeta_p^(mathrm(De))(2d+1)u^(2d+1)=-2F_mp.}, we obtain
\begin{equation}
    \begin{split}
        &\sum_{N=0}^{\infty}
        (-1)^N
        \bigl(
            -\zeta_{p,1}^{\mathrm{De}}(\{1,3\}^N,1)
            +\zeta_p^{\mathrm{De}}(\{3,1\}^N,2)
        \bigr)u^{4N+2}\\
        &\qquad=4F_+F_-.
    \end{split}
    \label{eq:sum_(N=0)^(-in-fty)(-1)^N(-zeta_(p,1)^(De)([1,3]^N,1)+zeta_p^(De)([3,1]^N,2))u^(4N+2)=4F_+F_-}
\end{equation}
Subtracting \eqref{eq:sum_(N=0)^(-in-fty)(-1)^N(-zeta_(p,1)^(De)([1,3]^N,1)+zeta_p^(De)([3,1]^N,2))u^(4N+2)=4F_+F_-} from
\eqref{eq:sum_(N=0)^(infty)(-1)^Nbigl(zeta_(p,1)^(mathrm(De))([1,3]^N,1)+zeta_p^(mathrm(De))([3,1]^N,2)bigr)u^(4N+2)=-2(F_+^2+F_-^2).} and dividing by $2$ proves
\eqref{eq:sum_(N=0)^-in-fty(-1)^Nzeta_(p,1)^(De)([1,3]^N,1)u^(4N+2)=-(F_++F_-)^2}.

It remains to compute the generating function for $\zeta_{p,2}^{\mathrm{De}}(\{1,3\}^N,1)$.
The odd case of \eqref{eq:sum_(i=0)^(n)(-1)^ix(yx)^ish(yx)^(n-i)=(-1)^(n/2)2^nx(y^2x^2)^(n/2)text((niseven)),(-1)^((n-1)/2)2^ny(x^2y^2)^((n-1)/2)x^2text((nisodd)),sum_(i=0)^(n)(-1)^ix(yx)^ish(xy)^(n-i)=(-1)^(n/2)2^n(x^2y^2)^(n/2)x,text((niseven)),(-1)^((n-1)/2)2^nx^2(y^2x^2)^((n-1)/2)y,text((nisodd)),} in Lemma~\ref{lem:sum_i(-1)^i*x(yx)^i-SHUFFLE-(yx)^(n-i)} gives
\begin{equation}
    \begin{split}
        &-\sum_{i=0}^{2N+1}
        (-1)^i
        \zeta_{p,1}^{\mathrm{De}}(\{2\}^i)
        Z_p^{\mathrm{De}}((xy)^{2N+1-i})\\
        &\qquad=2(-4)^N
        \zeta_{p,2}^{\mathrm{De}}(\{1,3\}^N,1).
    \end{split}
    \label{eq:-sum_(i=0)^(2N+1)(-1)^izeta_(p,1)^(mathrm(De))([2]^i)Z_p^(mathrm(De))((xy)^(2N+1-i))=2(-4)^Nzeta_(p,2)^(mathrm(De))([1,3]^N,1).}
\end{equation}
Taking the difference of the two products obtained from
\eqref{eq:sum_(d=0)^(infty)(pm2)^(-d)zeta_(p,1)^(mathrm(De))([2]^d)u^(2d+1)=-2sum_(d=0)^(infty)(mp2)^(-d)zeta_p^(mathrm(De))(2d+1)u^(2d+1)=-2F_mp.} and
\eqref{eq:sum_(d=0)^(infty)(pm2)^(-d)Z_p^(mathrm(De))((xy)^d)u^(2d)=1pmfrac12(sum_(d=0)^(infty)(pm2)^(-d)zeta_(p,1)^(mathrm(De))([2]^d)u^(2d+1))^2=1pm2F_mp^2.} retains only the terms with
odd total index. Thus
\begin{equation}
    \begin{split}
        &\sum_{N=0}^{\infty}
        (-1)^N
        \zeta_{p,2}^{\mathrm{De}}(\{1,3\}^N,1)u^{4N+3}\\
        &\qquad=-\frac12
        \bigl(
            (-2F_+)(1+2F_-^2)
            -(-2F_-)(1-2F_+^2)
        \bigr)\\
        &\qquad=F_+-F_-+2F_+F_-(F_++F_-).
    \end{split}
    \label{eq:sum_(N=0)^(infty)(-1)^Nzeta_(p,2)^(mathrm(De))([1,3]^N,1)u^(4N+3)=-frac12bigl((-2F_+)(1+2F_-^2)-(-2F_-)(1-2F_+^2)bigr)=F_+-F_-+2F_+F_-(F_++F_-).}
\end{equation}
This proves \eqref{eq:sum_(N=0)^-in-fty(-1)^Nzeta_(p,2)^(De)([1,3]^N,1)u^(4N+3)=F_+-F_-+2F_+F_-(F_++F_-)}.
\end{proof}

\subsection{A depth one congruence for Deligne's $p$-adic MZVs}
\label{subsec:depth-one-congruence}

To express the coefficients obtained from the generating functions in terms of
Bernoulli numbers, we need a congruence for Deligne's $p$-adic MZVs of depth one.
We first recall a formula of Ono, Sakurada, and Seki.

\begin{proposition}[{\cite[Theorem~3.2]{OSSFn}}]
\label{lem:zeta_(AA_n)(k)=(-1)^ksum_(l=1)^(n-1)binom(k+l-1)(l)Z_(AA_n)(k+l)pp_n^l}
    
    For positive integers $n$ and $k$, we have
\begin{equation}
    \zeta_{\AA_n}(k)
    =
    (-1)^k
    \sum_{l=1}^{n-1}
    \binom{k+l-1}{l}\mathfrak{Z}_{\AA_n}(k+l)\pp_n^l.
    \label{eq:zeta_(AA_n)(k)=(-1)^ksum_(l=1)^(n-1)binom(k+l-1)(l)Z_(AA_n)(k+l)pp_n^l}
\end{equation}
\end{proposition}
Note that \eqref{eq:zeta_(AA_n)(k)=(-1)^ksum_(l=1)^(n-1)binom(k+l-1)(l)Z_(AA_n)(k+l)pp_n^l} means
\begin{equation}
    \zeta_{<p}(k)
    \equiv
    (-1)^k
    \sum_{l=1}^{n-1}
    \binom{k+l-1}{l}
    B_{p,n}(k+l)p^l
    \pmod{p^n}
    \label{eq:zeta_(<p)(k)cong=(-1)^ksum_(l=1)^(n-1)binom(k+l-1)(l)B_(p,n)(k+l)p^lpmod(p^n)}
\end{equation}
holds for all sufficiently large primes $p$.

\begin{lemma}
\label{lem:zeta_p^(De)(k)pcong=B_(p,n)(k)ppmod(p^n)}
    
    For each positive integer $n$ and odd integer $k\geq3$,
    and for all sufficiently large primes $p$, we have
    \begin{equation}
        \zeta_p^{\mathrm{De}}(k)p
        \equiv
        B_{p,n}(k)p
        \pmod{p^n}.
    \label{eq:zeta_p^(De)(k)pcong=B_(p,n)(k)ppmod(p^n)}
\end{equation}
\end{lemma}
\begin{proof}
    For sufficiently large $p$, the depth one values
    $\zeta_p^{\mathrm{De}}(k+2j)$ occurring below belong to $\Z_p$
    by \cite{Chat17};
    see also \cite[Theorem~2.2(ii)]{Seki26}.
    The corresponding Bernoulli expressions $B_{p,n}(k+2j)$ also belong to $\Z_p$.
    Thus the case $n=1$ follows. Assume $n\geq2$.
    For $0\leq j\leq\lfloor(n-2)/2\rfloor$,
    Proposition~\ref{lem:zeta_(<p)(bk)} gives
    \begin{equation}
        \zeta_{<p}(k+2j-1)
        \equiv
        \sum_{\substack{l\geq0\\2l+1<n}}
        \binom{k+2j+2l-1}{2l+1}
        \zeta_p^{\mathrm{De}}(k+2j+2l)p^{2l+1}
        \pmod{p^n},
    \label{eq:zeta_(<p)(k+2j-1)}
\end{equation}
    since the depth one values of even weight vanish.
    On the other hand, Proposition~\ref{lem:zeta_(AA_n)(k)=(-1)^ksum_(l=1)^(n-1)binom(k+l-1)(l)Z_(AA_n)(k+l)pp_n^l} gives
    \begin{equation}
        \zeta_{<p}(k+2j-1)
        \equiv
        \sum_{\substack{l\geq0\\2l+1<n}}
        \binom{k+2j+2l-1}{2l+1}
        B_{p,n}(k+2j+2l)p^{2l+1}
        \pmod{p^n},
    \label{eq:zeta_(<p)(k+2j-1)-step2}
\end{equation}
    since the Bernoulli numbers with odd index greater than $1$ vanish.

    Put
    \begin{equation}
        D_j:=p^{2j+1}
        \bigl(
            \zeta_p^{\mathrm{De}}(k+2j)-B_{p,n}(k+2j)
        \bigr).
    \label{eq:D_j=p^(2j+1)(zeta_p^(De)(k+2j)-B_(p,n)(k+2j))}
\end{equation}
    Multiplying the two congruences by $p^{2j}$ and subtracting, we obtain
    \begin{equation}
        (k+2j-1)D_j
        +\sum_{\substack{l\geq1\\2j+2l+1<n}}
        \binom{k+2j+2l-1}{2l+1}D_{j+l}
        \equiv0\pmod{p^n}.
    \label{eq:(k+2j-1)D_j+sum_(substack(l>=12j+2l+1<n))binom(k+2j+2l-1)(2l+1)D_(j+l)cong=0pmod(p^n)}
\end{equation}

    For $j=\lfloor(n-2)/2\rfloor$, the sum is empty.
    Since $k+2j-1$ is a $p$-adic unit for sufficiently large $p$,
    we have $D_j\equiv0\pmod{p^n}$ for this $j$.
    Repeating this argument for smaller $j$, we obtain
    $D_j\equiv0\pmod{p^n}$ for all
    $0\leq j\leq\lfloor(n-2)/2\rfloor$.
    The case of $j=0$ implies the assertion.
\end{proof}

\section{Proofs of the main results}\label{sec:main-proofs}

Now we are ready to prove the main results.
Throughout this section, $p$ is assumed to be sufficiently large for each fixed $N$.

\subsection{Proof of Theorem~\ref{thm:zeta_(AA_3)([3,1]^N)}}

\begin{proposition}
\label{lem:sum_N(-1)^N*zeta_p^De(_0I_m([3,1]^N))*u^(4N+m)}
We have
\begin{align}
    \zeta_p^{\mathrm{De}}({}_0I_0(\{3,1\}^N))
    &=\delta_{N,0},
\\
    \zeta_p^{\mathrm{De}}({}_0I_1(\{3,1\}^N))
    &=-2(-4)^{-N}\zeta_p^{\mathrm{De}}(4N+1),
    \label{eq:zeta_p^(De)(()_0I_1([3,1]^N))=-2(-4)^(-N)zeta_p^(De)(4N+1)}
\\
    \zeta_p^{\mathrm{De}}({}_0I_2(\{3,1\}^N))
    &=2(-4)^{-N}
    \sum_{\substack{n_1,n_2\geq1\\n_1+n_2=2N}}
    \zeta_p^{\mathrm{De}}(2n_1+1)
    \zeta_p^{\mathrm{De}}(2n_2+1).
    \label{eq:zeta_p^(De)(()_0I_2([3,1]^N))}
\end{align}
\end{proposition}
\begin{proof}
For $m=0,1,2$, the definition of ${}_0I_m$ and
Remark~\ref{rem:zeta_p^(De)(()_mI_n(bk))=zeta_p^(De,*)(()_mI_n(bk))} give
\begin{equation}
    \begin{split}
        \zeta_p^{\mathrm{De}}({}_0I_m(\{3,1\}^N))
        &=
        \sum_{\substack{a,b\geq0\\a+b=N}}
        \zeta_p^{\mathrm{De}}(\{3,1\}^a)
        \zeta_{p,m}^{\mathrm{De}}(\{1,3\}^b)
        -
        \sum_{\substack{c,d\geq0\\c+d=N-1}}
        \zeta_p^{\mathrm{De}}(\{3,1\}^c,3)
        \zeta_{p,m}^{\mathrm{De}}(\{1,3\}^d,1).
    \end{split}
    \label{eq:zeta_p^(De)(()_0I_m([3,1]^N))}
\end{equation}
Thus the generating function for \eqref{eq:zeta_p^(De)(()_0I_m([3,1]^N))} is given by
\begin{equation}
    \begin{split}
        &\sum_{N=0}^{\infty}
        (-1)^N\zeta_p^{\mathrm{De}}({}_0I_m(\{3,1\}^N))u^{4N+m}
        \\
        &=
        \biggl(
            \sum_{a=0}^{\infty}
            (-1)^a\zeta_p^{\mathrm{De}}(\{3,1\}^a)u^{4a}
        \biggr)
        \biggl(
            \sum_{b=0}^{\infty}
            (-1)^b\zeta_{p,m}^{\mathrm{De}}(\{1,3\}^b)u^{4b+m}
        \biggr)
        \\
        &\quad+
        \biggl(
            \sum_{c=0}^{\infty}
            (-1)^c\zeta_p^{\mathrm{De}}(\{3,1\}^c,3)u^{4c+3}
        \biggr)
        \biggl(
            \sum_{d=0}^{\infty}
            (-1)^d\zeta_{p,m}^{\mathrm{De}}(\{1,3\}^d,1)u^{4d+1+m}
        \biggr).
    \end{split}
    \label{eq:sum_(N=0)^(infty)(-1)^Nzeta_p^(mathrm(De))(()_0I_m([3,1]^N))u^(4N+m)=(sum_(a=0)^(infty)(-1)^azeta_p^(mathrm(De))([3,1]^a)u^(4a))(sum_(b=0)^(infty)(-1)^bzeta_(p,m)^(mathrm(De))([1,3]^b)u^(4b+m))+(sum_(c=0)^(infty)(-1)^czeta_p^(mathrm(De))([3,1]^c,3)u^(4c+3))(sum_(d=0)^(infty)(-1)^dzeta_(p,m)^(mathrm(De))([1,3]^d,1)u^(4d+1+m)).}
\end{equation}
By Proposition~\ref{lem:sum_N(-1)^N*zeta_p^De([1,3]^N)*u^(4N)=1-and-shifted-series}, the right-hand side simplifies as follows.
\begin{alignat}{2}
    m=0\colon &\qquad &(1-F_+^2+F_-^2)+(F_+-F_-)(F_++F_-)&=1,
    \label{eq:(1-F_+^2+F_-^2)+(F_+-F_-)(F_++F_-)=1}
\\[4pt]
    m=1\colon &\qquad &-(1-F_+^2+F_-^2)(F_++F_-)
      -(F_+-F_-)(F_++F_-)^2
      &=-(F_++F_-),
    \label{eq:-(1-F_+^2+F_-^2)(F_++F_-)-(F_+-F_-)(F_++F_-)^2=-(F_++F_-)}
\\[4pt]
    m=2\colon &\qquad &2F_+F_-(1-F_+^2+F_-^2)
      +(F_+-F_-)\bigl(F_+-F_-+2F_+F_-(F_++F_-)\bigr)
      &=F_+^2+F_-^2.
    \label{eq:2F_+F_-(1-F_+^2+F_-^2)+(F_+-F_-)(F_+-F_-+2F_+F_-(F_++F_-))=F_+^2+F_-^2}
\end{alignat}
Comparing the coefficients of $u^{4N+m}$ for $m=0,1,2$, we obtain
\begin{equation}
    \begin{split}
        (-1)^N\zeta_p^{\mathrm{De}}({}_0I_0(\{3,1\}^N))
        &=[u^{4N}]1=\delta_{N,0},
        \\
        (-1)^N\zeta_p^{\mathrm{De}}({}_0I_1(\{3,1\}^N))
        &=-[u^{4N+1}](F_++F_-)
        \\
        &=-2\cdot4^{-N}\zeta_p^{\mathrm{De}}(4N+1),
        \\
        (-1)^N\zeta_p^{\mathrm{De}}({}_0I_2(\{3,1\}^N))
        &=[u^{4N+2}](F_+^2+F_-^2)
        \\
        &=2\cdot4^{-N}
        \sum_{\substack{n_1,n_2\geq1\\n_1+n_2=2N}}
        \zeta_p^{\mathrm{De}}(2n_1+1)
        \zeta_p^{\mathrm{De}}(2n_2+1).
    \end{split}
\end{equation}
Here the terms with $n_1=0$ or $n_2=0$ vanish since $\zeta_p^{\mathrm{De}}(1)=0$.
Multiplying each identity by $(-1)^N$ gives the result.
\end{proof}

\begin{proof}[Proof of Theorem~\ref{thm:zeta_(AA_3)([3,1]^N)}]
The case $N=0$ follows from the empty index convention and
$\mathfrak Z_{\AA_3}(1)=0$. It therefore suffices to consider $N\geq1$.
By Proposition~\ref{lem:zeta_(<p)(bk)},
Remark~\ref{rem:zeta_p^(De)(()_mI_n(bk))=zeta_p^(De,*)(()_mI_n(bk))}, and
Proposition~\ref{lem:sum_N(-1)^N*zeta_p^De(_0I_m([3,1]^N))*u^(4N+m)}, we have
\begin{equation}
    \begin{split}
        \zeta_{<p}(\{3,1\}^N)
        &\equiv-2(-4)^{-N}
        \zeta_p^{\mathrm{De}}(4N+1)p
        \\
        &\quad+2(-4)^{-N}
        \sum_{\substack{n_1,n_2\geq1\\n_1+n_2=2N}}
        \zeta_p^{\mathrm{De}}(2n_1+1)
        \zeta_p^{\mathrm{De}}(2n_2+1)p^2
        \pmod{p^3}.
    \end{split}
    \label{eq:zeta_(<p)([3,1]^N)}
\end{equation}

By Lemma~\ref{lem:zeta_p^(De)(k)pcong=B_(p,n)(k)ppmod(p^n)} with $n=3$, we have
\begin{equation}
    \begin{split}
        \zeta_{<p}(\{3,1\}^{N})
        &\equiv
        -2(-4)^{-N}B_{p,3}(4N+1)p
        \\
        &\quad+2(-4)^{-N}
        \sum_{\substack{n_1,n_2\geq1\\n_1+n_2=2N}}
        B_{p,3}(2n_1+1)
        B_{p,3}(2n_2+1)p^2
        \pmod{p^3}.
    \end{split}
    \label{eq:zeta_(<p)([3,1]^(N))}
\end{equation}
Passing to $\AA_3$
proves \eqref{eq:zeta_(AA_3)([3,1]^N)} for $N\geq1$.
The summation may be extended to $n_1,n_2\geq0$ because
$\mathfrak Z_{\AA_3}(1)=0$.
Together with the case $N=0$, this completes the proof.
\end{proof}

\subsection{Proof of Theorem~\ref{thm:zeta_(AA_3)([1,3]^N,1)=-(-4)^(-N)mathfrakZ_(AA_3)(4N+3)pp_3^2}}

\begin{proposition}
\label{lem:sum_N(-1)^N*zeta_p^De(_0I_m([1,3]^N,1))*u^(4N+1+m)}
We have
\begin{align}
    \zeta_p^{\mathrm{De}}({}_0I_0(\{1,3\}^N,1))
    &=0,
\\
    \zeta_p^{\mathrm{De}}({}_0I_1(\{1,3\}^N,1))
    &=0,
\\
    \zeta_p^{\mathrm{De}}({}_0I_2(\{1,3\}^N,1))
    &=-(-4)^{-N}\zeta_p^{\mathrm{De}}(4N+3).
\end{align}
\end{proposition}
\begin{proof}
For $m=0,1,2$, the definition of ${}_0I_m$ and
Remark~\ref{rem:zeta_p^(De)(()_mI_n(bk))=zeta_p^(De,*)(()_mI_n(bk))} give
\begin{equation}
    \begin{split}
        \zeta_p^{\mathrm{De}}({}_0I_m(\{1,3\}^N,1))
        &=
        \sum_{\substack{a,b\geq0\\a+b=N}}
        \zeta_p^{\mathrm{De}}(\{1,3\}^a,1)
        \zeta_{p,m}^{\mathrm{De}}(\{1,3\}^b)
        \\
        &\quad-
        \sum_{\substack{a,b\geq0\\a+b=N}}
        \zeta_p^{\mathrm{De}}(\{1,3\}^a)
        \zeta_{p,m}^{\mathrm{De}}(\{1,3\}^b,1).
    \end{split}
    \label{eq:zeta_p^(De)(()_0I_m([1,3]^N,1))}
\end{equation}
The generating function for the preceding identity is given by
\begin{equation}
    \begin{split}
        &\sum_{N=0}^{\infty}
        (-1)^N\zeta_p^{\mathrm{De}}({}_0I_m(\{1,3\}^N,1))u^{4N+1+m}
        \\
        &=
        \biggl(
            \sum_{a=0}^{\infty}
            (-1)^a\zeta_p^{\mathrm{De}}(\{1,3\}^a,1)u^{4a+1}
        \biggr)
        \biggl(
            \sum_{b=0}^{\infty}
            (-1)^b\zeta_{p,m}^{\mathrm{De}}(\{1,3\}^b)u^{4b+m}
        \biggr)
        \\
        &\quad-
        \biggl(
            \sum_{a=0}^{\infty}
            (-1)^a\zeta_p^{\mathrm{De}}(\{1,3\}^a)u^{4a}
        \biggr)
        \biggl(
            \sum_{b=0}^{\infty}
            (-1)^b\zeta_{p,m}^{\mathrm{De}}(\{1,3\}^b,1)u^{4b+1+m}
        \biggr).
    \end{split}
    \label{eq:sum_(N=0)^(infty)(-1)^Nzeta_p^(mathrm(De))(()_0I_m([1,3]^N,1))u^(4N+1+m)=(sum_(a=0)^(infty)(-1)^azeta_p^(mathrm(De))([1,3]^a,1)u^(4a+1))(sum_(b=0)^(infty)(-1)^bzeta_(p,m)^(mathrm(De))([1,3]^b)u^(4b+m))-(sum_(a=0)^(infty)(-1)^azeta_p^(mathrm(De))([1,3]^a)u^(4a))(sum_(b=0)^(infty)(-1)^bzeta_(p,m)^(mathrm(De))([1,3]^b,1)u^(4b+1+m)).}
\end{equation}
Both sums satisfy $a+b=N$, so the minus sign is preserved.
By Proposition~\ref{lem:sum_N(-1)^N*zeta_p^De([1,3]^N)*u^(4N)=1-and-shifted-series}, the right-hand side simplifies as follows.
\begin{alignat}{2}
    m=0\colon &\qquad &(F_++F_-)-(F_++F_-)&=0,
    \label{eq:(F_++F_-)-(F_++F_-)=0}
\\[4pt]
    m=1\colon &\qquad &-(F_++F_-)^2+(F_++F_-)^2&=0,
    \label{eq:-(F_++F_-)^2+(F_++F_-)^2=0}
\\[4pt]
    m=2\colon &\qquad &2F_+F_-(F_++F_-)
      -\bigl(F_+-F_-+2F_+F_-(F_++F_-)\bigr)
      &=-(F_+-F_-).
    \label{eq:2F_+F_-(F_++F_-)-(F_+-F_-+2F_+F_-(F_++F_-))=-(F_+-F_-)}
\end{alignat}
Comparing the coefficients of $u^{4N+1}$ and $u^{4N+2}$ for
$m=0$ and $m=1$, respectively, gives the first two identities.
For $m=2$, we have
\begin{equation}
    \begin{split}
        (-1)^N\zeta_p^{\mathrm{De}}({}_0I_2(\{1,3\}^N,1))
        &=-[u^{4N+3}](F_+-F_-)
        \\
        &=-\bigl(2^{-2N-1}-(-2)^{-2N-1}\bigr)
        \zeta_p^{\mathrm{De}}(4N+3)
        \\
        &=-4^{-N}\zeta_p^{\mathrm{De}}(4N+3).
    \end{split}
\end{equation}
Multiplying by $(-1)^N$ gives the third identity.
\end{proof}

\begin{proof}[Proof of Theorem~\ref{thm:zeta_(AA_3)([1,3]^N,1)=-(-4)^(-N)mathfrakZ_(AA_3)(4N+3)pp_3^2}]
By Proposition~\ref{lem:zeta_(<p)(bk)},
Remark~\ref{rem:zeta_p^(De)(()_mI_n(bk))=zeta_p^(De,*)(()_mI_n(bk))}, and
Proposition~\ref{lem:sum_N(-1)^N*zeta_p^De(_0I_m([1,3]^N,1))*u^(4N+1+m)}, we have
\begin{equation}
    \zeta_{<p}(\{1,3\}^N,1)
    \equiv
    -(-4)^{-N}\zeta_p^{\mathrm{De}}(4N+3)p^2
    \pmod{p^3}.
    \label{eq:zeta_(<p)([1,3]^N,1)cong=-(-4)^(-N)zeta_p^(De)(4N+3)p^2pmod(p^3)}
\end{equation}
Applying Lemma~\ref{lem:zeta_p^(De)(k)pcong=B_(p,n)(k)ppmod(p^n)} with $n=3$ and $k=4N+3$
and multiplying its congruence by $p$ gives
\begin{equation}
    \zeta_{<p}(\{1,3\}^N,1)
    \equiv
    -(-4)^{-N}
    B_{p,3}(4N+3)p^2
    \pmod{p^3}.
    \label{eq:zeta_(<p)([1,3]^N,1)cong=-(-4)^(-N)B_(p,3)(4N+3)p^2pmod(p^3)}
\end{equation}
Passing to $\AA_3$, we obtain \eqref{eq:zeta_(AA_3)([1,3]^N,1)=-(-4)^(-N)mathfrakZ_(AA_3)(4N+3)pp_3^2}, which completes
the proof.
\end{proof}

\subsection{Proof of Theorem~\ref{thm:zeta_(AA_3)([1,3]^N)}}

\begin{proposition}
\label{lem:zeta_p^(De)(()_0I_0([1,3]^N))}
We have
\begin{align}
    \zeta_p^{\mathrm{De}}({}_0I_0(\{1,3\}^N))
    &=\delta_{N,0},
    \label{eq:zeta_p^(De)(()_0I_0([1,3]^N))=delta_(N,0)}
    \\
    \zeta_p^{\mathrm{De}}({}_0I_1(\{1,3\}^N))
    &=
    \bigl(2(-4)^{-N}-4\bigr)
    \zeta_p^{\mathrm{De}}(4N+1),
    \label{eq:zeta_p^(De)(()_0I_1([1,3]^N))=(2(-4)^(-N)-4)zeta_p^(De)(4N+1)}
\\
    \zeta_p^{\mathrm{De}}({}_1I_1(\{1,3\}^N))
    &=-4
    \sum_{\substack{n_1,n_2\geq0\\n_1+n_2=N}}
    \bigl((-4)^{-N}-(-4)^{-n_1}-(-4)^{-n_2}\bigr)
    \zeta_p^{\mathrm{De}}(4n_1+1)
    \zeta_p^{\mathrm{De}}(4n_2+1),
    \label{eq:zeta_p^De(_1I_1([1,3]^N))=-4*sum_(a+b=N)((-4)^(-N)-(-4)^(-a)-(-4)^(-b))*zeta_p^De(4a+1)zeta_p^De(4b+1)}
\\
    \zeta_p^{\mathrm{De}}({}_0I_2(\{1,3\}^N))
    &=-2(-4)^{-N}
    \sum_{\substack{n_1,n_2\geq0\\n_1+n_2=N-1}}
    \zeta_p^{\mathrm{De}}(4n_1+3)
    \zeta_p^{\mathrm{De}}(4n_2+3)
    \\
    &\qquad+2
    \sum_{\substack{n_1,n_2\geq0\\n_1+n_2=N}}
    \bigl((-4)^{-n_1}-2\bigr)\bigl((-4)^{-n_2}-2\bigr)
    \zeta_p^{\mathrm{De}}(4n_1+1)
    \zeta_p^{\mathrm{De}}(4n_2+1).
    \label{eq:zeta_p^(De)(()_0I_2([1,3]^N))}
\end{align}
\end{proposition}
\begin{proof}
For $N=0$, all four identities follow from the empty index convention,
$\sigma_m(\emptyset)=0$ for $m\geq1$, and $\zeta_p^{\mathrm{De}}(1)=0$.
Let $N\geq1$.
By Lemma~\ref{lem:()_0I_0([a,b]^N)=(-1)^N([a+b]^N)} and Corollary~\ref{cor:zeta_p^(De)([2k]^N)=delta_(N,0)},
\begin{equation}
    \begin{split}
        \zeta_p^{\mathrm{De}}({}_0I_0(\{1,3\}^N))
        &=(-1)^N\zeta_p^{\mathrm{De}}(\{4\}^N)=0.
    \end{split}
    \label{eq:zeta_p^(De)(()_0I_0([1,3]^N))}
\end{equation}
This proves \eqref{eq:zeta_p^(De)(()_0I_0([1,3]^N))=delta_(N,0)} for $N\geq1$.

We next evaluate $\zeta_p^{\mathrm{De}}({}_0I_1(\{1,3\}^N))$.
By Lemmas~\ref{lem:sigma_m(bk*bl)} and~\ref{lem:()_0I_0([a,b]^N)=(-1)^N([a+b]^N)}, we have
\begin{equation}
    \begin{split}
        {}_0I_1(\{1,3\}^N)+{}_1I_0(\{1,3\}^N)
        &=(-1)^N\sigma_1(\{4\}^N).
    \end{split}
    \label{eq:()_0I_1([1,3]^N)+()_1I_0([1,3]^N)}
\end{equation}
Applying $\zeta_p^{\mathrm{De}}$ and using
\eqref{eq:zeta_(p,1)^(De)([k]^N)=-k(-1)^Nzeta_p^(De)(kN+1)} with $k=4$, we obtain
\begin{equation}
    \begin{split}
        \zeta_p^{\mathrm{De}}({}_0I_1(\{1,3\}^N))
        +\zeta_p^{\mathrm{De}}({}_1I_0(\{1,3\}^N))
        &=-4\zeta_p^{\mathrm{De}}(4N+1).
    \end{split}
    \label{eq:zeta_p^(De)(()_0I_1([1,3]^N))+zeta_p^(De)(()_1I_0([1,3]^N))}
\end{equation}

By Lemma~\ref{lem:()_mI_n(k_1,ldots,k_r)=(-1)^(wt(bk))()_nI_m(k_r,ldots,k_1)} and
\eqref{eq:zeta_p^(De)(()_0I_1([3,1]^N))=-2(-4)^(-N)zeta_p^(De)(4N+1)},
\begin{equation}
    \zeta_p^{\mathrm{De}}({}_1I_0(\{1,3\}^N))
    =
    \zeta_p^{\mathrm{De}}({}_0I_1(\{3,1\}^N))
    =
    -2(-4)^{-N}\zeta_p^{\mathrm{De}}(4N+1),
    \label{eq:zeta_p^(De)(()_1I_0([1,3]^N))=zeta_p^(De)(()_0I_1([3,1]^N))=-2(-4)^(-N)zeta_p^(De)(4N+1)}
\end{equation}
which, together with \eqref{eq:zeta_p^(De)(()_0I_1([1,3]^N))+zeta_p^(De)(()_1I_0([1,3]^N))}, proves \eqref{eq:zeta_p^(De)(()_0I_1([1,3]^N))=(2(-4)^(-N)-4)zeta_p^(De)(4N+1)}.

To evaluate $\zeta_p^{\mathrm{De}}({}_0I_2(\{1,3\}^N))$,
we first compute $\zeta_p^{\mathrm{De}}({}_1I_1(\{1,3\}^N))$.
By definition and Remark~\ref{rem:zeta_p^(De)(()_mI_n(bk))=zeta_p^(De,*)(()_mI_n(bk))},
\begin{equation}
    \begin{split}
        \zeta_p^{\mathrm{De}}({}_1I_1(\{1,3\}^N))
        &=
        \sum_{\substack{a,b\geq0\\a+b=N}}
        \zeta_{p,1}^{\mathrm{De}}(\{1,3\}^{a})
        \zeta_{p,1}^{\mathrm{De}}(\{3,1\}^{b})
        \\
        &\quad-
        \sum_{\substack{c,d\geq0\\c+d=N-1}}
        \zeta_{p,1}^{\mathrm{De}}(\{1,3\}^c,1)
        \zeta_{p,1}^{\mathrm{De}}(\{3,1\}^d,3).
    \end{split}
    \label{eq:zeta_p^(De)(()_1I_1([1,3]^N))}
\end{equation}
By \eqref{eq:sum_(N=0)^-in-fty(-1)^Nzeta_p^(De)([1,3]^N)u^(4N)=1}, \eqref{eq:sum_(N=0)^-in-fty(-1)^Nzeta_p^(De)([1,3]^N,1)u^(4N+1)=F_++F_-},
\eqref{eq:sum_(N=0)^-in-fty(-1)^Nzeta_(p,1)^(De)([1,3]^N)u^(4N+1)=-(F_++F_-)}, and
\eqref{eq:sum_(N=0)^-in-fty(-1)^Nzeta_(p,1)^(De)([1,3]^N,1)u^(4N+2)=-(F_++F_-)^2}, for $j\geq0$,
\begin{align}
    \zeta_p^{\mathrm{De}}(\{1,3\}^j)
    &=\delta_{j,0},
    \label{eq:zeta_p^(De)([1,3]^j)=delta_(j,0)}
\\
    \zeta_p^{\mathrm{De}}(\{1,3\}^j,1)
    &=2(-4)^{-j}\zeta_p^{\mathrm{De}}(4j+1),
    \label{eq:zeta_p^(De)([1,3]^j,1)=2(-4)^(-j)zeta_p^(De)(4j+1)}
\\
    \zeta_{p,1}^{\mathrm{De}}(\{1,3\}^j)
    &=-2(-4)^{-j}\zeta_p^{\mathrm{De}}(4j+1),
    \label{eq:zeta_(p,1)^(De)([1,3]^j)=-2(-4)^(-j)zeta_p^(De)(4j+1)}
\\
    \zeta_{p,1}^{\mathrm{De}}(\{1,3\}^j,1)
    &=-4(-4)^{-j}
    \sum_{\substack{n_1,n_2\geq0
\\n_1+n_2=j}}
    \zeta_p^{\mathrm{De}}(4n_1+1)
    \zeta_p^{\mathrm{De}}(4n_2+1).
    \label{eq:zeta_p^De(_1I_1([1,3]^N))=-8*(-4)^(-N)*sum_j(2*4^j-1)*sum_(n_1+n_2=j)zeta_p^De(4n_1+1)zeta_p^De(4n_2+1)}
\end{align}
Since $\zeta_p^{\mathrm{De}}(1)=0$, the terms with $n_1=0$ or $n_2=0$
in \eqref{eq:zeta_p^De(_1I_1([1,3]^N))=-8*(-4)^(-N)*sum_j(2*4^j-1)*sum_(n_1+n_2=j)zeta_p^De(4n_1+1)zeta_p^De(4n_2+1)} vanish.
The same convention is used in the sums below.
Substituting the above evaluations into \eqref{eq:zeta_p^(De)(()_1I_1([1,3]^N))} gives
\begin{equation}
    \begin{split}
        &\zeta_p^{\mathrm{De}}({}_1I_1(\{1,3\}^N))
        \\
        &=-2
        \sum_{\substack{a,b\geq0\\a+b=N}}
        (-4)^{-a}
        \zeta_p^{\mathrm{De}}(4a+1)
        \zeta_{p,1}^{\mathrm{De}}(\{3,1\}^{b})
        \\
        &\quad+4
        \sum_{\substack{c,d,e\geq0\\c+d+e=N-1}}
        (-4)^{-c-d}
        \zeta_p^{\mathrm{De}}(4c+1)
        \zeta_p^{\mathrm{De}}(4d+1)
        \zeta_{p,1}^{\mathrm{De}}(\{3,1\}^{e},3).
    \end{split}
    \label{eq:zeta_p^(De)(()_1I_1([1,3]^N))-step2}
\end{equation}
Writing $(a,b)=(n_1,n_2)$ in the first sum and setting
$n_1=c$ and $n_2=d+e+1$ in the second, we obtain
\begin{equation}
    \begin{split}
        &\zeta_p^{\mathrm{De}}({}_1I_1(\{1,3\}^N))
        \\
        &=-2
        \sum_{\substack{n_1,n_2\geq0\\n_1+n_2=N}}
        (-4)^{-n_1}
        \zeta_p^{\mathrm{De}}(4n_1+1)
        \Biggl[
            \zeta_{p,1}^{\mathrm{De}}(\{3,1\}^{n_2})
            \\
        &\qquad\qquad-2
            \sum_{\substack{d,e\geq0\\d+e=n_2-1}}
            (-4)^{-d}
            \zeta_p^{\mathrm{De}}(4d+1)
            \zeta_{p,1}^{\mathrm{De}}(\{3,1\}^{e},3)
        \Biggr].
    \end{split}
    \label{eq:zeta_p^(De)(()_1I_1([1,3]^N))-step3}
\end{equation}
On the other hand, by the definition of $ {}_0I_1$,
\eqref{eq:zeta_p^(De)([1,3]^j)=delta_(j,0)}, and \eqref{eq:zeta_p^(De)([1,3]^j,1)=2(-4)^(-j)zeta_p^(De)(4j+1)},
\begin{equation}
    \begin{split}
        \zeta_p^{\mathrm{De}}({}_0I_1(\{1,3\}^{n_2}))
        &=\zeta_{p,1}^{\mathrm{De}}(\{3,1\}^{n_2})
        \\
        &\quad-2
        \sum_{\substack{d,e\geq0\\d+e=n_2-1}}
        (-4)^{-d}
        \zeta_p^{\mathrm{De}}(4d+1)
        \zeta_{p,1}^{\mathrm{De}}(\{3,1\}^{e},3).
    \end{split}
    \label{eq:zeta_p^(De)(()_0I_1([1,3]^b))}
\end{equation}
Thus \eqref{eq:zeta_p^(De)(()_1I_1([1,3]^N))-step3} and
\eqref{eq:zeta_p^(De)(()_0I_1([1,3]^N))=(2(-4)^(-N)-4)zeta_p^(De)(4N+1)} give
\begin{equation}
    \begin{split}
        \zeta_p^{\mathrm{De}}({}_1I_1(\{1,3\}^N))
        &=-2
        \sum_{\substack{n_1,n_2\geq0\\n_1+n_2=N}}
        (-4)^{-n_1}
        \zeta_p^{\mathrm{De}}(4n_1+1)
        \zeta_p^{\mathrm{De}}({}_0I_1(\{1,3\}^{n_2}))
        \\
        &=-4
        \sum_{\substack{n_1,n_2\geq0\\n_1+n_2=N}}
        \bigl((-4)^{-N}-2(-4)^{-n_1}\bigr)
        \zeta_p^{\mathrm{De}}(4n_1+1)
        \zeta_p^{\mathrm{De}}(4n_2+1).
    \end{split}
    \label{eq:zeta_p^(De)(()_1I_1([1,3]^N))-step4}
\end{equation}
Averaging this with the formula obtained by exchanging $n_1$ and $n_2$
gives \eqref{eq:zeta_p^De(_1I_1([1,3]^N))=-4*sum_(a+b=N)((-4)^(-N)-(-4)^(-a)-(-4)^(-b))*zeta_p^De(4a+1)zeta_p^De(4b+1)}.

We now return to $\zeta_p^{\mathrm{De}}({}_0I_2(\{1,3\}^N))$.
By Lemmas~\ref{lem:sigma_m(bk*bl)} and~\ref{lem:()_0I_0([a,b]^N)=(-1)^N([a+b]^N)}, we have
\begin{equation}
    \begin{split}
        {}_0I_2(\{1,3\}^N)
        +{}_1I_1(\{1,3\}^N)
        +{}_2I_0(\{1,3\}^N)
        &=(-1)^N\sigma_2(\{4\}^N).
    \end{split}
    \label{eq:()_0I_2([1,3]^N)+()_1I_1([1,3]^N)+()_2I_0([1,3]^N)}
\end{equation}
Applying $\zeta_p^{\mathrm{De}}$ and using
\eqref{eq:zeta_(p,2)^De([k]^N)=k^2/2*(-1)^N*sum_ij(zeta_p^De(k(i+1)+1)zeta_p^De(k(j+1)+1))} with $k=4$,
we obtain the following identity after replacing $i+1$ and $j+1$ by
$n_1$ and $n_2$, respectively, and using $\zeta_p^{\mathrm{De}}(1)=0$.
\begin{equation}
    \zeta_p^{\mathrm{De}}({}_0I_2(\{1,3\}^N))
    +\zeta_p^{\mathrm{De}}({}_1I_1(\{1,3\}^N))
    +\zeta_p^{\mathrm{De}}({}_2I_0(\{1,3\}^N))
    =
    8
    \sum_{\substack{n_1,n_2\geq0\\n_1+n_2=N}}
    \zeta_p^{\mathrm{De}}(4n_1+1)
    \zeta_p^{\mathrm{De}}(4n_2+1).
    \label{eq:zeta_p^(De)(()_0I_2([1,3]^N))+zeta_p^(De)(()_1I_1([1,3]^N))+zeta_p^(De)(()_2I_0([1,3]^N))-step2}
\end{equation}
Since $\zeta_p^{\mathrm{De}}(1)=0$, the sum in \eqref{eq:zeta_p^(De)(()_0I_2([3,1]^N))} may be extended to $n_1,n_2\geq0$.
By Lemma~\ref{lem:()_mI_n(k_1,ldots,k_r)=(-1)^(wt(bk))()_nI_m(k_r,ldots,k_1)} and \eqref{eq:zeta_p^(De)(()_0I_2([3,1]^N))},
\begin{equation}
    \begin{split}
        \zeta_p^{\mathrm{De}}({}_2I_0(\{1,3\}^N))
        &=\zeta_p^{\mathrm{De}}({}_0I_2(\{3,1\}^N))
        \\
        &=2(-4)^{-N}
        \sum_{\substack{n_1,n_2\geq0\\n_1+n_2=2N}}
        \zeta_p^{\mathrm{De}}(2n_1+1)
        \zeta_p^{\mathrm{De}}(2n_2+1).
    \end{split}
    \label{eq:zeta_p^(De)(()_2I_0([1,3]^N))}
\end{equation}

In \eqref{eq:zeta_p^(De)(()_2I_0([1,3]^N))}, $n_1$ and $n_2$ are both
even or both odd. Hence
\begin{equation}
    \begin{split}
        \zeta_p^{\mathrm{De}}({}_2I_0(\{1,3\}^N))
        &=2(-4)^{-N}
        \sum_{\substack{n_1,n_2\geq0\\n_1+n_2=N}}
        \zeta_p^{\mathrm{De}}(4n_1+1)
        \zeta_p^{\mathrm{De}}(4n_2+1)
        \\
        &\quad+2(-4)^{-N}
        \sum_{\substack{n_1,n_2\geq0\\n_1+n_2=N-1}}
        \zeta_p^{\mathrm{De}}(4n_1+3)
        \zeta_p^{\mathrm{De}}(4n_2+3).
    \end{split}
    \label{eq:zeta_p^(De)(()_2I_0([1,3]^N))-step2}
\end{equation}
By \eqref{eq:zeta_p^De(_1I_1([1,3]^N))=-4*sum_(a+b=N)((-4)^(-N)-(-4)^(-a)-(-4)^(-b))*zeta_p^De(4a+1)zeta_p^De(4b+1)},
\eqref{eq:zeta_p^(De)(()_0I_2([1,3]^N))+zeta_p^(De)(()_1I_1([1,3]^N))+zeta_p^(De)(()_2I_0([1,3]^N))-step2},
and \eqref{eq:zeta_p^(De)(()_2I_0([1,3]^N))-step2}, we obtain
\eqref{eq:zeta_p^(De)(()_0I_2([1,3]^N))}.
\end{proof}

\begin{proof}[Proof of Theorem~\ref{thm:zeta_(AA_3)([1,3]^N)}]
The case $N=0$ follows from the empty index convention and
$\mathfrak Z_{\AA_3}(1)=0$. Let $N\geq1$.
By Proposition~\ref{lem:zeta_(<p)(bk)} and
Remark~\ref{rem:zeta_p^(De)(()_mI_n(bk))=zeta_p^(De,*)(()_mI_n(bk))}, we have
\begin{equation}
    \zeta_{<p}(\{1,3\}^N)
    \equiv
    \zeta_p^{\mathrm{De}}({}_0I_0(\{1,3\}^N))
    +\zeta_p^{\mathrm{De}}({}_0I_1(\{1,3\}^N))p
    +\zeta_p^{\mathrm{De}}({}_0I_2(\{1,3\}^N))p^2
    \pmod{p^3}.
    \label{eq:zeta_(<p)([1,3]^N)}
\end{equation}

Substituting the evaluations in Proposition~\ref{lem:zeta_p^(De)(()_0I_0([1,3]^N))}
into \eqref{eq:zeta_(<p)([1,3]^N)}, we have
\begin{equation}
    \begin{split}
        \zeta_{<p}(\{1,3\}^N)
        &\equiv
        \bigl(2(-4)^{-N}-4\bigr)\zeta_p^{\mathrm{De}}(4N+1)p
        \\
        &\quad-2(-4)^{-N}
        \sum_{\substack{n_1,n_2\geq0\\n_1+n_2=N-1}}
        \zeta_p^{\mathrm{De}}(4n_1+3)
        \zeta_p^{\mathrm{De}}(4n_2+3)p^2
        \\
        &\quad+2
        \sum_{\substack{n_1,n_2\geq0\\n_1+n_2=N}}
        \bigl((-4)^{-n_1}-2\bigr)\bigl((-4)^{-n_2}-2\bigr)
        \zeta_p^{\mathrm{De}}(4n_1+1)
        \zeta_p^{\mathrm{De}}(4n_2+1)p^2
        \pmod{p^3}.
    \end{split}
    \label{eq:zeta_(<p)([1,3]^N)-step2}
\end{equation}
Finally, Lemma~\ref{lem:zeta_p^(De)(k)pcong=B_(p,n)(k)ppmod(p^n)} with $n=3$ gives,
for fixed odd integers $k,l\geq3$ and sufficiently large $p$,
\begin{equation}
    \begin{split}
        p^2\zeta_p^{\mathrm{De}}(k)\zeta_p^{\mathrm{De}}(l)
        &\equiv
        p^2
        B_{p,3}(k)
        B_{p,3}(l)
        \pmod{p^3}.
    \end{split}
    \label{eq:p^2zeta_p^(De)(k)zeta_p^(De)(l)}
\end{equation}
Using these congruences and passing to $\AA_3$ proves
\eqref{eq:zeta_(AA_3)([1,3]^N)} for $N\geq1$.
Here the terms with $n_1=0$ or $n_2=0$ in the final sum vanish by
$\zeta_p^{\mathrm{De}}(1)=\mathfrak Z_{\AA_3}(1)=0$.
Together with the case $N=0$, this completes the proof.
\end{proof}
\section{Shifted repeated indices and their evaluations}
\label{sec:shifted-repeated}

In Section~\ref{sec:main-proofs}, we encountered diagonal sums of total orders
one and two for the index $(\{1,3\}^N)$. More generally, let $a,b$ be
positive odd integers and let $m$ be a nonnegative integer.
By the second identity in Lemma~\ref{lem:sigma_m(bk*bl)} and by
Lemma~\ref{lem:()_0I_0([a,b]^N)=(-1)^N([a+b]^N)}, we have
\begin{equation}
    \sum_{i=0}^m {}_iI_{m-i}(\{a,b\}^N)
    =(-1)^N\sigma_m(\{a+b\}^N).
    \label{eq:sum_(i=0)^m()_iI_(m-i)([a,b]^N)=(-1)^Nsigma_m([a+b]^N)}
\end{equation}

For $(a,b)=(1,3)$, the right-hand side involves the shift of $(\{4\}^N)$.
Hirose, Murahara, and Saito expressed $\zeta_1^*(\{4\}^N)$ as a polynomial
in RZVs in the proofs of Lemma~2.26 and Theorem~1.1
in \cite{HMS24}.
The author obtained a similar expression for $\zeta_2^*(\{4\}^N)$ modulo
$\pi^2\mathcal Z$ in \cite{Fujita}.
On the finite side, \eqref{eq:zeta_p^(De)(()_0I_1([1,3]^N))+zeta_p^(De)(()_1I_0([1,3]^N))} and
\eqref{eq:zeta_p^(De)(()_0I_2([1,3]^N))+zeta_p^(De)(()_1I_1([1,3]^N))+zeta_p^(De)(()_2I_0([1,3]^N))-step2},
together with the depth one congruence in Section~\ref{subsec:depth-one-congruence},
give polynomial expressions in Bernoulli numbers.
Do similar expressions hold for arbitrary $m$ and positive odd integers $a,b$?

To answer this question, we first give a formula for $\sigma_m(\{k\}^N)$
in the harmonic algebra of indices. Taking $k=a+b$ and applying $\zeta^*$,
we obtain a polynomial in RZVs modulo $\pi^2\mathcal Z$.
Applying $\zeta_p^{\mathrm{De}}$ to the same formula and using the depth one
congruence, we obtain a congruence in terms of Bernoulli numbers.

A partition of a nonnegative integer $m$ is a finite sequence
$\lambda=(\lambda_1,\ldots,\lambda_\ell)$ of positive integers satisfying
$\lambda_1\geq\cdots\geq\lambda_\ell$ and
$\lambda_1+\cdots+\lambda_\ell=m$. The notation $\lambda\vdash m$ means
that $\lambda$ is a partition of $m$. Its length is $l(\lambda):=\ell$,
and $m_h(\lambda):=\#\{i\mid\lambda_i=h\}$ is the multiplicity of the part $h$.
Put
\begin{equation}
    C_\lambda:=\frac{m!}{\displaystyle
        \prod_{i=1}^{l(\lambda)}\lambda_i!
        \prod_{h\geq1}m_h(\lambda)!}.
    \label{eq:C_lambda=frac(m!)(prod_(i=1)^(l(lambda))lambda_i!prod_(h>=1)m_h(lambda)!)}
\end{equation}
The unique partition of $0$ is the empty partition, for which
$l(\emptyset)=0$ and $C_\emptyset=1$. The rising factorial is written as
$(x)_j:=x(x+1)\cdots(x+j-1)$, with $(x)_0:=1$.
For indices $\bk_1,\ldots,\bk_\ell$, the notation
$\bigast_{i=1}^{\ell}\bk_i$ means the iterated harmonic product
$\bk_1*\cdots*\bk_\ell$. An empty harmonic product means the empty index.

Let $X$ and $Y$ be commuting indeterminates.
The harmonic product $*$ extends to $\mathcal{I}\llbracket X,Y\rrbracket$
by the Cauchy product.
For $A\in\mathcal{I}\llbracket X,Y\rrbracket$ with zero constant term, put
\begin{equation}
    \begin{split}
        A^{*0}:=\emptyset,
        \qquad
        A^{*r}:=\underbrace{A*\cdots*A}_{r}
        \quad(r\geq1),
        \qquad
        \exp_*(A)
        &:=
        \sum_{r=0}^\infty
        \frac{A^{*r}}{r!}.
    \end{split}
\end{equation}
\begin{theorem}
\label{thm:sigma_m([k]^N)}
For a positive integer $k$, we have
\begin{multline}
    \sum_{N=0}^\infty 
    \sum_{m=0}^\infty 
    \sigma_m(\{k\}^N)
    X^N 
    Y^m
    \\=
    \exp_*
    \biggl(
        \sum_{i=1}^\infty
        \sum_{j=1}^\infty
        (-1)^{i-1}
        \frac{k(ki+1)_{j-1}}{j!}
        (ki+j)
        X^i 
        Y^j
    \biggr)
    *
    \biggl(
        \sum_{L=0}^\infty
        (\{k\}^L)
        X^L
    \biggr).
    \label{eq:gen func of sigma_m({k}^N)}
\end{multline}
In particular, for a nonnegative integer $m$, we have
\begin{equation}
    \begin{split}
        \sigma_m(\{k\}^N)
        &=\sum_{\lambda\vdash m}
        \frac{k^{l(\lambda)}C_\lambda}{m!}
        \sum_{\substack{e_1,\ldots,e_{l(\lambda)}\geq0\\
            e_1+\cdots+e_{l(\lambda)}\leq N-l(\lambda)}}
        (-1)^{e_1+\cdots+e_{l(\lambda)}}
        \\
        &\quad\times
        \prod_{i=1}^{l(\lambda)}
        \bigl(k(e_i+1)+1\bigr)_{\lambda_i-1}
        \biggl(\bigast_{i=1}^{l(\lambda)}
            (k(e_i+1)+\lambda_i)\biggr)
        *(\{k\}^{N-l(\lambda)-e_1-\cdots-e_{l(\lambda)}}).
    \end{split}
    \label{eq:sigma_m([k]^N)}
\end{equation}
\end{theorem}
\begin{proof}
    We first show \eqref{eq:gen func of sigma_m({k}^N)}.
    By \eqref{eq:Ncdot([k]^N)=sum_(i=1)^N(-1)^(i-1)(ik)*([k]^(N-i))}, we have
    \begin{equation}
        \begin{split}
            \frac{d}{dX}
            \sum_{N=0}^\infty
            (\{k\}^N)
            X^N
            &=
            \Biggl(
                \sum_{i=1}^\infty
                (-1)^{i-1}
                (ki)
                X^{i-1}
            \Biggr)
            *
            \Biggl(
                \sum_{L=0}^\infty
                (\{k\}^L)
                X^L
            \Biggr).
        \end{split}
    \end{equation}
    Both sides of the following identity satisfy this differential
    equation and have the empty index as their constant term.
    Since the equation determines the remaining coefficients recursively,
    we obtain
    \begin{equation}
        \begin{split}
            \sum_{N=0}^\infty
            (\{k\}^N)
            X^N
            &=
            \exp_*
            \Biggl(
                \sum_{i=1}^\infty
                \frac{(-1)^{i-1}}{i}
                (ki)
                X^i
            \Biggr).
        \end{split}
    \end{equation}
    By \eqref{eq:sigma_m(bk*bl)=sum_(i=0)^msigma_i(bk)*sigma_(m-i)(bl)}, we have
    \begin{equation}
        \begin{split}
            \sum_{m=0}^\infty
            \sigma_m(\bk*\bl)
            Y^m
            &=
            \Biggl(
                \sum_{i=0}^\infty
                \sigma_i(\bk)
                Y^i
            \Biggr)
            *
            \Biggl(
                \sum_{j=0}^\infty
                \sigma_j(\bl)
                Y^j
            \Biggr).
        \end{split}
    \end{equation}
    Applying $\sum_{m=0}^{\infty}\sigma_m Y^m$ to the exponential identity coefficientwise and using
    $\sigma_j((ki))=\binom{ki+j-1}{j}(ki+j)$, we obtain
    \begin{multline}
        \sum_{N=0}^\infty
        \sum_{m=0}^\infty
        \sigma_m(\{k\}^N)
        X^N
        Y^m
        \\
        \begin{aligned}[c]
            &=
            \exp_*
            \Biggl(
                \sum_{i=1}^\infty
                \frac{(-1)^{i-1}}{i}
                X^i
                \sum_{j=0}^\infty
                \binom{ki+j-1}{j}
                (ki+j)
                Y^j
            \Biggr)
            \\
            &=
            \exp_*
            \Biggl(
                \sum_{i=1}^\infty
                \sum_{j=1}^\infty
                \frac{(-1)^{i-1}}{i}
                \binom{ki+j-1}{j}
                (ki+j)
                X^i
                Y^j
            \Biggr)
            *
            \exp_*
            \Biggl(
                \sum_{i=1}^\infty
                \frac{(-1)^{i-1}}{i}
                (ki)
                X^i
            \Biggr)
            \\
            &=
            \exp_*
            \Biggl(
                \sum_{i=1}^\infty
                \sum_{j=1}^\infty
                (-1)^{i-1}
                \frac{k(ki+1)_{j-1}}{j!}
                (ki+j)
                X^i
                Y^j
            \Biggr)
            *
            \Biggl(
                \sum_{L=0}^\infty
                (\{k\}^L)
                X^L
            \Biggr),
        \end{aligned}
    \end{multline}
    which implies \eqref{eq:gen func of sigma_m({k}^N)}.

    Next, we show \eqref{eq:sigma_m([k]^N)}.
    For $m=0$, only the empty partition occurs, and both sides equal $(\{k\}^N)$.
    For $N=0$ and $m\geq1$, both sides are zero.
    Let $m\geq1$.
    By \eqref{eq:gen func of sigma_m({k}^N)}, 
    \begin{equation}
        \begin{split}
            \sigma_m(\{k\}^N)
            &=
            [X^NY^m]
            \Biggl\{
                \sum_{r=0}^\infty
                \frac{1}{r!}
                \Biggl(
                    \sum_{i=1}^\infty
                    \sum_{j=1}^\infty
                    (-1)^{i-1}
                    \frac{k(ki+1)_{j-1}}{j!}
                    (ki+j)
                    X^i 
                    Y^j
                \Biggr)^{*r}
                *
                \Biggl(
                    \sum_{L=0}^\infty
                    (\{k\}^L)
                    X^L
                \Biggr)
            \Biggr\}.
        \end{split}
    \end{equation}
    Fix $r\geq 1$.
    Expanding the expression in parentheses, we obtain
    \begin{multline}
        \Biggl(
            \sum_{i=1}^\infty
            \sum_{j=1}^\infty
            (-1)^{i-1}
            \frac{k(ki+1)_{j-1}}{j!}
            (ki+j)
            X^i 
            Y^j
        \Biggr)^{*r}
        \\
        \begin{aligned}[c]
            &=
            \sum_{j_1=1}^\infty
            \cdots
            \sum_{j_r=1}^\infty
            \bigast_{s=1}^{r}
            \Biggl(
                \sum_{i_s=1}^\infty
                (-1)^{i_s-1}
                \frac{k(ki_s+1)_{j_s-1}}{j_s!}
                (ki_s+j_s)
                X^{i_s}
            \Biggr)
            Y^{j_1+\cdots+j_r}.
        \end{aligned}
    \end{multline}
    Since 
    \begin{equation}
        [Y^m]Y^{j_1+\cdots+j_r}
        =
        \begin{cases}
            1&(j_1+\cdots+j_r=m),
            \\
            0&(j_1+\cdots+j_r\neq m),
        \end{cases}
    \end{equation}
    and $[Y^m]1=0$, only the terms with $1\leq r\leq m$ contribute. Thus we obtain
    \begin{multline}
        \sigma_m(\{k\}^N)
        \\
        \begin{aligned}[c]
            &=
            [X^N]
            \Biggl\{
                \sum_{r=1}^m
                \frac{1}{r!}
                \sum_{\substack{
                    j_1,\ldots,j_r\geq 1 
                    \\
                    j_1+\cdots+j_r=m
                }}
                \bigast_{s=1}^{r}
                \Biggl(
                    \sum_{i_s=1}^\infty
                    (-1)^{i_s-1}
                    \frac{k(ki_s+1)_{j_s-1}}{j_s!}
                    (ki_s+j_s)
                    X^{i_s}
                \Biggr)
                *
                \Biggl(
                    \sum_{L=0}^\infty
                    (\{k\}^L)
                    X^L
                \Biggr)
            \Biggr\}.
        \end{aligned}
    \end{multline}
    For fixed $r$, the harmonic product above is unchanged by permuting
    $j_1,\ldots,j_r$. For each partition $\lambda$ of $m$ of length $r$,
    grouping the distinct permutations of its parts gives the coefficient
    \begin{equation}
        \label{eq:1overr!timespermutations(lambda)prod(k/lambda_s!)=k^rC_lambda/m!}
        \frac{1}{r!}
        \frac{r!}{\prod_{h\geq1}m_h(\lambda)!}
        \prod_{s=1}^r\frac{k}{\lambda_s!}
        =
        \frac{k^r C_\lambda}{m!}.
    \end{equation}
    Grouping these terms and then putting $i_s=e_s+1$, we obtain
    \begin{equation}
        \begin{split}
            \sigma_m(\{k\}^N)
            &=
            [X^N]
            \Biggl\{
                \sum_{\lambda\vdash m} 
                \frac{k^{l(\lambda)} C_\lambda}{m!}
                \bigast_{s=1}^{l(\lambda)}
                \Biggl(
                    \sum_{i_s=1}^\infty
                    (-1)^{i_s-1}
                    (ki_s+1)_{\lambda_s-1}
                    (ki_s+\lambda_s)
                    X^{i_s}
                \Biggr)
                *
                \Biggl(
                    \sum_{L=0}^\infty
                    (\{k\}^L)
                    X^L
                \Biggr)
            \Biggr\}
            \\
            &=
            [X^N]
            \Biggl\{
                \sum_{\lambda\vdash m} 
                \frac{k^{l(\lambda)} C_\lambda}{m!}
                \sum_{\substack{
                    e_1,\ldots,e_{l(\lambda)}\geq 0 
                }}
                (-1)^{e_1+\cdots+e_{l(\lambda)}}
                \Biggl(
                \prod_{s=1}^{l(\lambda)}
                    (k(e_s+1)+1)_{\lambda_s-1}
                \Biggr)
                \\
                &\qquad\qquad
                \Biggl(
                    \bigast_{s=1}^{l(\lambda)}
                    (k(e_s+1)+\lambda_s)
                \Biggr)
                X^{l(\lambda)+e_1+\cdots+e_{l(\lambda)}} 
                *
                \Biggl(
                    \sum_{L=0}^\infty
                    (\{k\}^L)
                    X^L
                \Biggr)
            \Biggr\}
            \\
            &=
            \sum_{\lambda\vdash m} 
            \frac{k^{l(\lambda)} C_\lambda}{m!}
            \sum_{\substack{
                e_1,\ldots,e_{l(\lambda)}\geq 0 
                \\
                e_1+\cdots+e_{l(\lambda)}\leq N-l(\lambda)
            }}
            (-1)^{e_1+\cdots+e_{l(\lambda)}}
            \Biggl(
            \prod_{s=1}^{l(\lambda)}
                (k(e_s+1)+1)_{\lambda_s-1}
            \Biggr)
            \\
            &\qquad\qquad
            \Biggl(
                \bigast_{s=1}^{l(\lambda)}
                (k(e_s+1)+\lambda_s)
            \Biggr)
            *
            (\{k\}^{N-l(\lambda)-e_1-\cdots - e_{l(\lambda)}}).
        \end{split}
    \end{equation}
    For the last equality, we used
    \begin{equation}
        \label{eq:[X^N]X^(l(lambda)+sum_e)sum_L([k]^L)X^L}
        \begin{split}
            &[X^N]\Biggl(
                X^{l(\lambda)+e_1+\cdots+e_{l(\lambda)}}
                \sum_{L=0}^\infty
                (\{k\}^L)X^L
            \Biggr)
            \\
            &\quad=
            \begin{cases}
                (\{k\}^{N-l(\lambda)-e_1-\cdots-e_{l(\lambda)}})
                &\text{if }e_1+\cdots+e_{l(\lambda)}\leq N-l(\lambda),\\
                0&\text{otherwise}.
            \end{cases}
        \end{split}
    \end{equation}
    This completes the proof.
\end{proof}

Applying $\zeta^*$ to \eqref{eq:sigma_m([k]^N)} gives the following corollary.
\begin{corollary}
\label{cor:zeta_m^*(([k]^N))}

Let $k$ be a positive integer and let $m$ be a nonnegative integer.
Then
\begin{equation}
    \begin{split}
        \zeta^*(\sigma_m((\{k\}^N)))
        &=\sum_{\lambda\vdash m}\frac{k^{l(\lambda)}C_\lambda}{m!}
        \sum_{\substack{e_1,\ldots,e_{l(\lambda)}\geq0\\
            e_1+\cdots+e_{l(\lambda)}\leq N-l(\lambda)}}
        (-1)^{e_1+\cdots+e_{l(\lambda)}}\\
        &\quad\times\prod_{i=1}^{l(\lambda)}
        \bigl(k(e_i+1)+1\bigr)_{\lambda_i-1}
        \zeta(k(e_i+1)+\lambda_i)\\
        &\quad\times\zeta^*((\{k\}^{N-l(\lambda)-e_1-\cdots-e_{l(\lambda)}})).
    \end{split}
    \label{eq:zeta_m^*(([k]^N))}
\end{equation}
In particular, if $k$ is even, then
\begin{equation}
    \begin{split}
        (-1)^N
        \zeta^*(\sigma_m((\{k\}^N)))
        &\equiv\sum_{\lambda\vdash m}
        \frac{(-k)^{l(\lambda)}C_\lambda}{m!}
        \sum_{\substack{e_1,\ldots,e_{l(\lambda)}\geq0\\
            e_1+\cdots+e_{l(\lambda)}=N-l(\lambda)}}\\
        &\quad\times\prod_{i=1}^{l(\lambda)}
        \bigl(k(e_i+1)+1\bigr)_{\lambda_i-1}
        \zeta(k(e_i+1)+\lambda_i)\pmod{\pi^2\mathcal Z}.
    \end{split}
    \label{eq:(-1)^Nzeta_m^*(([k]^N))}
\end{equation}
\end{corollary}

Applying $\zeta_p^{\mathrm{De}}$ to \eqref{eq:sigma_m([k]^N)}
and using \eqref{eq:zeta_p^(De)([2k]^N)=delta_(N,0)} together with the congruence
\begin{equation}
    \zeta_p^{\mathrm{De}}(l)\equiv B_{p,n+1}(l)\pmod{p^n}
    \qquad(l\geq2)
    \label{eq:zeta_p^(De)(l)cong=B_(p,n+1)(l)pmod(p^n)(l>=2)}
\end{equation}
for all sufficiently large primes $p$, we obtain the following corollary.
For odd $l$, the congruence follows from
Lemma~\ref{lem:zeta_p^(De)(k)pcong=B_(p,n)(k)ppmod(p^n)}
with $n+1$ in place of $n$ after division by $p$.
For even $l$, both sides vanish for all sufficiently large primes $p$.
\begin{corollary}
\label{cor:(-1)^Nzeta_(p,m)^(De)(([k]^N))}

Let $k$ be a positive even integer and let $m$ be a nonnegative integer.
For every positive integer $n$ and all sufficiently large
primes $p$, we have
\begin{equation}
    \begin{split}
        (-1)^N\zeta_{p}^{\mathrm{De}}(\sigma_m((\{k\}^N)))
        &\equiv \sum_{\lambda\vdash m}
        \frac{(-k)^{l(\lambda)}C_\lambda}{m!}
        \sum_{\substack{e_1,\ldots,e_{l(\lambda)}\geq0\\
            e_1+\cdots+e_{l(\lambda)}=N-l(\lambda)}}\\
        &\quad\times\prod_{i=1}^{l(\lambda)}
        \bigl(k(e_i+1)+1\bigr)_{\lambda_i-1}
        B_{p,n+1}(k(e_i+1)+\lambda_i)\pmod{p^n}.
    \end{split}
    \label{eq:(-1)^Nzeta_(p,m)^(De)(([k]^N))}
\end{equation}
\end{corollary}

\par\begingroup
We conclude this section by discussing the relation between
the evaluations in \eqref{eq:(-1)^Nzeta_m^*(([k]^N))} and
\eqref{eq:(-1)^Nzeta_(p,m)^(De)(([k]^N))} and the symmetric sum formula
of Ono--Sakurada--Seki \cite[Theorem~5.1]{OSSFn}.
By \eqref{eq:zeta_(HS)^*(bk)} and the definition of ${}_0I_m$, we have
\begin{equation}
    \zeta_{\HS}^*(\bk)
    =
    \sum_{m=0}^{\infty}\zeta^*\bigl({}_0I_m(\bk)\bigr)t^m
    \in\ZZ\llbracket t\rrbracket.
    \label{eq:zeta_(HS)^*(bk)=sum_m(zeta^*(()_0I_m(bk))t^m)}
\end{equation}

\begin{proposition}
\label{lem:sum_m(zeta_(HS)^*(sigma_m([k]^N))t^m)-and-sum_m(zeta_(<p)(sigma_m([k]^N))p^m)}
Let $k$ be a positive even integer.
We have
\begin{equation}
    \begin{split}
        \sum_{m=0}^{\infty}\zeta_{\HS}^*\bigl(\sigma_m(\{k\}^N)\bigr)t^m
        &=\sum_{i=0}^N \zeta(\{k\}^{N-i})
          \sum_{m=0}^{\infty}\zeta^*\bigl(\sigma_m(\{k\}^i)\bigr)t^m\\
        &\equiv\sum_{m=0}^{\infty}\zeta^*\bigl(\sigma_m(\{k\}^N)\bigr)t^m
          \pmod{\pi^2\ZZ\llbracket t\rrbracket}.
    \end{split}
    \label{eq:sum_m(zeta_(HS)^*(sigma_m([k]^N))t^m)cong=sum_m(zeta^*(sigma_m([k]^N))t^m)}
\end{equation}
For every prime $p$, we have
\begin{equation}
    \begin{split}
        \sum_{m=0}^{\infty}
        \zeta_{<p}\bigl(\sigma_m(\{k\}^N)\bigr)p^m
        &=\zeta_{<p}(\{k\}^N)\\
        &=\sum_{m=0}^{\infty}
        \zeta_p^{\mathrm{De}}\bigl(\sigma_m(\{k\}^N)\bigr)p^m.
    \end{split}
    \label{eq:sum_m(zeta_(<p)(sigma_m([k]^N))p^m)=zeta_(<p)([k]^N)=sum_m(zeta_(p,m)^(De)([k]^N)p^m)}
\end{equation}
\end{proposition}

\begin{proof}
First, we prove \eqref{eq:sum_m(zeta_(HS)^*(sigma_m([k]^N))t^m)cong=sum_m(zeta^*(sigma_m([k]^N))t^m)}.
\begin{multline}
    \sum_{m=0}^\infty
    \zeta_{\HS}^*(\sigma_m(\{k\}^N))
    t^m
    \\
    =
    \sum_{i=0}^N
    \sum_{\substack{
        l_1,\ldots,l_N\geq 0
        \\
        r_{i+1},\ldots,r_N\geq 0
    }}
    (-1)^{l_{i+1}+\cdots+l_N}
    \Biggl(
        \prod_{h=1}^i
        \binom{k+l_h-1}{l_h}
    \Biggr)
    \Biggl(
        \prod_{j=i+1}^N
        \binom{k+l_j-1}{l_j}
        \binom{k+l_j+r_j-1}{r_j}
    \Biggr)
    \\
    \times
    \zeta(k+l_1,\ldots,k+l_i)
    \zeta^*(k+l_N+r_N,\ldots,k+l_{i+1}+r_{i+1})
    t^{l_1+\cdots+l_N+r_{i+1}+\cdots+r_N}.
\end{multline}
Here, let $q_j=l_j+r_j$ for $j=i+1,\ldots,N$.
Since 
\begin{equation}
    \begin{split}
        \binom{k+l_j-1}{l_j}
        \binom{k+q_j-1}{q_j-l_j}
        =
        \binom{k+q_j-1}{q_j}
        \binom{q_j}{l_j},
    \end{split}
\end{equation}
we have
\begin{equation}
    \begin{split}
        \sum_{m=0}^\infty
        \zeta_{\HS}^*(\sigma_m(\{k\}^N))
        t^m
        &=
        \sum_{i=0}^N
        \sum_{\substack{
            l_1,\ldots,l_i\geq 0
            \\
            q_{i+1},\ldots,q_N\geq 0
        }}
        \Biggl(
            \prod_{h=1}^i
            \binom{k+l_h-1}{l_h}
        \Biggr)
        \Biggl(
            \prod_{j=i+1}^N
            \binom{k+q_j-1}{q_j}
            \sum_{l_j=0}^{q_j}
            (-1)^{l_j}
            \binom{q_j}{l_j}
        \Biggr)
        \\
        &\quad \times
        \zeta(k+l_1,\ldots,k+l_i)
        \zeta^*(k+q_N,\ldots,k+q_{i+1})
        t^{l_1+\cdots+l_i+q_{i+1}+\cdots+q_N}.
    \end{split}
\end{equation}
By the binomial theorem, we have
\begin{equation}
    \sum_{l_j=0}^{q_j}
    (-1)^{l_j}
    \binom{q_j}{l_j}
    = \delta_{q_j,0}.
\end{equation}
Thus we obtain
\begin{equation}
    \begin{split}
        \sum_{m=0}^\infty
        \zeta_{\HS}^*(\sigma_m(\{k\}^N))
        t^m
        &=
        \sum_{i=0}^N
        \zeta(\{k\}^{N-i})
        \sum_{m=0}^\infty
        \zeta^*(\sigma_m(\{k\}^i))
        t^m.
    \end{split}
\end{equation}
Since $\zeta(\{k\}^{N-i})\equiv 0\pmod{\pi^2\ZZ}$ for $i<N$, we have
\begin{equation}
    \sum_{m=0}^\infty
    \zeta_{\HS}^*(\sigma_m(\{k\}^N))
    t^m
    \equiv
    \sum_{m=0}^\infty
    \zeta^*(\sigma_m(\{k\}^N))
    t^m
    \pmod{\pi^{2}\ZZ\llbracket t\rrbracket},
\end{equation}
which proves \eqref{eq:sum_m(zeta_(HS)^*(sigma_m([k]^N))t^m)cong=sum_m(zeta^*(sigma_m([k]^N))t^m)}.

We next prove \eqref{eq:sum_m(zeta_(<p)(sigma_m([k]^N))p^m)=zeta_(<p)([k]^N)=sum_m(zeta_(p,m)^(De)([k]^N)p^m)}.
Expanding $\sigma_m$ and summing over $m$, we obtain
\begin{equation}
    \begin{split}
        \sum_{m=0}^{\infty}
        \zeta_{<p}\bigl(\sigma_m(\{k\}^N)\bigr)p^m
        &=\sum_{0<n_1<\cdots<n_N<p}
          \sum_{l_1,\ldots,l_N\geq0}
          \prod_{j=1}^N
          \binom{k+l_j-1}{l_j}\frac{p^{l_j}}{n_j^{k+l_j}}\\
        &=\sum_{0<n_1<\cdots<n_N<p}
          \prod_{j=1}^N\frac{1}{(p-n_j)^k}
          =\zeta_{<p}(\{k\}^N).
    \end{split}
    \label{eq:sum_m(zeta_(<p)(sigma_m([k]^N))p^m)=sum_n(prod_j(n_j-p)^(-k))}
\end{equation}
Here the binomial series converges since $p/n_j\in p\Z_p$.
In the last line we used that $k$ is even and made the substitution
$(n_1,\ldots,n_N)\mapsto(p-n_N,\ldots,p-n_1)$.
The second equality in
\eqref{eq:sum_m(zeta_(<p)(sigma_m([k]^N))p^m)=zeta_(<p)([k]^N)=sum_m(zeta_(p,m)^(De)([k]^N)p^m)} follows from Proposition~\ref{lem:zeta_(<p)(bk)},
since $\zeta_p^{\mathrm{De}}(\{k\}^i)=\delta_{i,0}$ by
\eqref{eq:zeta_p^(De)([2k]^N)=delta_(N,0)}.
\end{proof}

\begin{remark}
In the symmetric sum formula of Ono--Sakurada--Seki
\cite[Theorem~5.1]{OSSFn}, take all $N$ entries equal to a positive
even integer $k$ and divide both sides by $N!$.
For even $k$, the middle expression in \eqref{eq:sum_m(zeta_(HS)^*(sigma_m([k]^N))t^m)cong=sum_m(zeta^*(sigma_m([k]^N))t^m)} is the defining expansion
of $\zeta_{\HS}^*(\{k\}^N)$ in \eqref{eq:zeta_(HS)^*(bk)}.
At any truncation order greater than $m$, apply
\cite[Theorem~3.2]{OSSFn} to each depth one value on the right-hand side
of the symmetric sum formula. Taking the coefficient of $t^m$ on both sides
and multiplying by $(-1)^N$ gives \eqref{eq:(-1)^Nzeta_m^*(([k]^N))}.

On the finite side, multiply both sides of
\eqref{eq:(-1)^Nzeta_(p,m)^(De)(([k]^N))} by $(-1)^Np^m$
and sum over $m=0,\ldots,n-1$.
By Section~\ref{subsec:depth-one-congruence},
$pB_{p,n+1}(l)\equiv pB_{p,n}(l)\pmod{p^n}$ for each $l\geq2$
and all sufficiently large primes $p$.
Thus Proposition~\ref{lem:zeta_(<p)(bk)} and
\eqref{eq:sum_m(zeta_(<p)(sigma_m([k]^N))p^m)=zeta_(<p)([k]^N)=sum_m(zeta_(p,m)^(De)([k]^N)p^m)}
give an explicit expression
for $\zeta_{\AA_n}(\{k\}^N)$ as a polynomial in $\pp_n$ and
$\mathfrak Z_{\AA_n}(l)$ with rational coefficients.
The same evaluation follows from the symmetric sum formula above
and Proposition~\ref{lem:zeta_(AA_n)(k)=(-1)^ksum_(l=1)^(n-1)binom(k+l-1)(l)Z_(AA_n)(k+l)pp_n^l}.
Theorem~\ref{thm:sigma_m([k]^N)} gives a common explanation for these
two formulas by determining the shift in the harmonic algebra of indices
before either evaluation is applied.
\end{remark}
\par\endgroup

\section*{Use of AI}
The author used ChatGPT (OpenAI, GPT-6.3 Astra Pro) to discuss mathematical
questions and assist in drafting and revising the manuscript. The author
has verified all mathematical arguments and takes full responsibility
for the content of this paper.


\end{document}